\documentclass[11pt, reqno]{amsart}
\usepackage{enumitem}
\makeatletter
\newcommand{\mylabel}[2]{#2\def\@currentlabel{#2}\label{#1}}
\makeatother
\usepackage{array}
\usepackage[english]{babel}
\usepackage[top=1in, bottom=1in, left=1in, right=1in]{geometry}
\expandafter\let\csname ver@amsthm.sty\endcsname\relax

\usepackage{tikz}

\usepackage{amsmath}
\usepackage{amssymb}
\usepackage{mathdots}
\usepackage{mathtools}

\usepackage{dsfont}
\usepackage{chngpage}

\usepackage{hyperref}
\usepackage{amsthm}
\usepackage[capitalize,noabbrev]{cleveref}

\allowdisplaybreaks

\numberwithin{equation}{section}
\numberwithin{figure}{section}

\newtheorem{thm}{Theorem}[section]
\newtheorem{lemma}[thm]{Lemma}

\newtheorem{Example}[thm]{Example}

\newtheorem{Remark}[thm]{Remark}

\crefname{thm}{Theorem}{Theorems}
\crefname{lemma}{Lemma}{Lemmas}
\crefname{cor}{Corollary}{Corollaries}
\crefname{prop}{Proposition}{Propositions}

\crefname{example}{Example}{Examples}
\crefname{remark}{Remark}{Remarks}

\newcommand{\emailhref}[1]{\email{\href{#1}{#1}}}
\newcommand{\M}{\operatorname{M}}
\newcommand{\wt}{\operatorname{wt}}

\title[Lozenge Tilings of Hexagons with Intrusions III: Holes on Three Crossing Lines]{Lozenge Tilings of Hexagons with Intrusions III:\\ Holes on Three Crossing Lines}

\author[Seok Hyun Byun]{Seok Hyun Byun}\emailhref{sbyun@amherst.edu}
\address{Department of Mathematics, Amherst College, Amherst, MA 01002, U.S.A.}

\author[Tri Lai]{Tri Lai}\emailhref{tlai3@unl.edu}
\address{Department of Mathematics, University of Nebraska – Lincoln, Lincoln, NE 68588, U.S.A.}
\thanks{T.L. was supported in part by Simons Collaboration Grant (\#585923).}

\begin{document}

\begin{abstract}
We study the lozenge tiling enumeration of punctured hexagonal regions that have intrusions and unit holes along three long diagonals. Under a certain weight assignment on lozenges, we show that the ratio of the tiling generating functions of two such regions is given by a simple product formula. We then consider regions that are hybrids of regions studied by the first author (hexagons with intrusions) and Ciucu and Krattenthaler (S-cored hexagons), and explain why the tiling generating functions of these regions are given by simple product formulas.
\end{abstract}

\maketitle

\section{Introduction}\label{sec:1}

\textit{A lozenge} is a union of two adjacent unit triangles on the triangular grid that share an edge. \textit{A lozenge tiling} of a region is a collection of lozenges that covers the region without gaps and overlaps. MacMahon \cite{M} showed\footnote{MacMahon originally stated this theorem in terms of plane partitions. This lozenge tiling interpretation is due to David and Tomei \cite{DT}.} that the number of lozenge tilings of a hexagon with sides of length $a$, $b$, $c$, $a$, $b$, and $c$ in cyclic order is given by the following simple product formula:
\begin{equation}\label{eaa}
    \prod_{i=1}^{a}\prod_{j=1}^{b}\prod_{k=1}^{c}\frac{i+j+k-1}{i+j+k-2}=\frac{H(a)H(b)H(c)H(a+b+c)}{H(a+b)H(b+c)H(c+a)},
\end{equation}
where $H(n)\coloneqq\prod_{i=0}^{n-1}i!$ for nonnegative integers $n$. To generalize this formula, researchers have introduced holes into hexagonal regions and enumerated their lozenge tilings (see, for example, \cite{B2, BL1, BL2, Ciucu2005PP1, ciucu2017other, CEKZ2001Core, CK2013dual, CL2019doubly, fulmek2023damaged, Lai2017threedents, Lai2017boundaryfern, Lai2020centralholedent, Lai2022offcentral, lai2019shamrockaxis, rosengren2016selberg}). Here we present two such results, which are the motivation for this paper.

\begin{figure}
    \centering
    \includegraphics[width=0.7\textwidth]{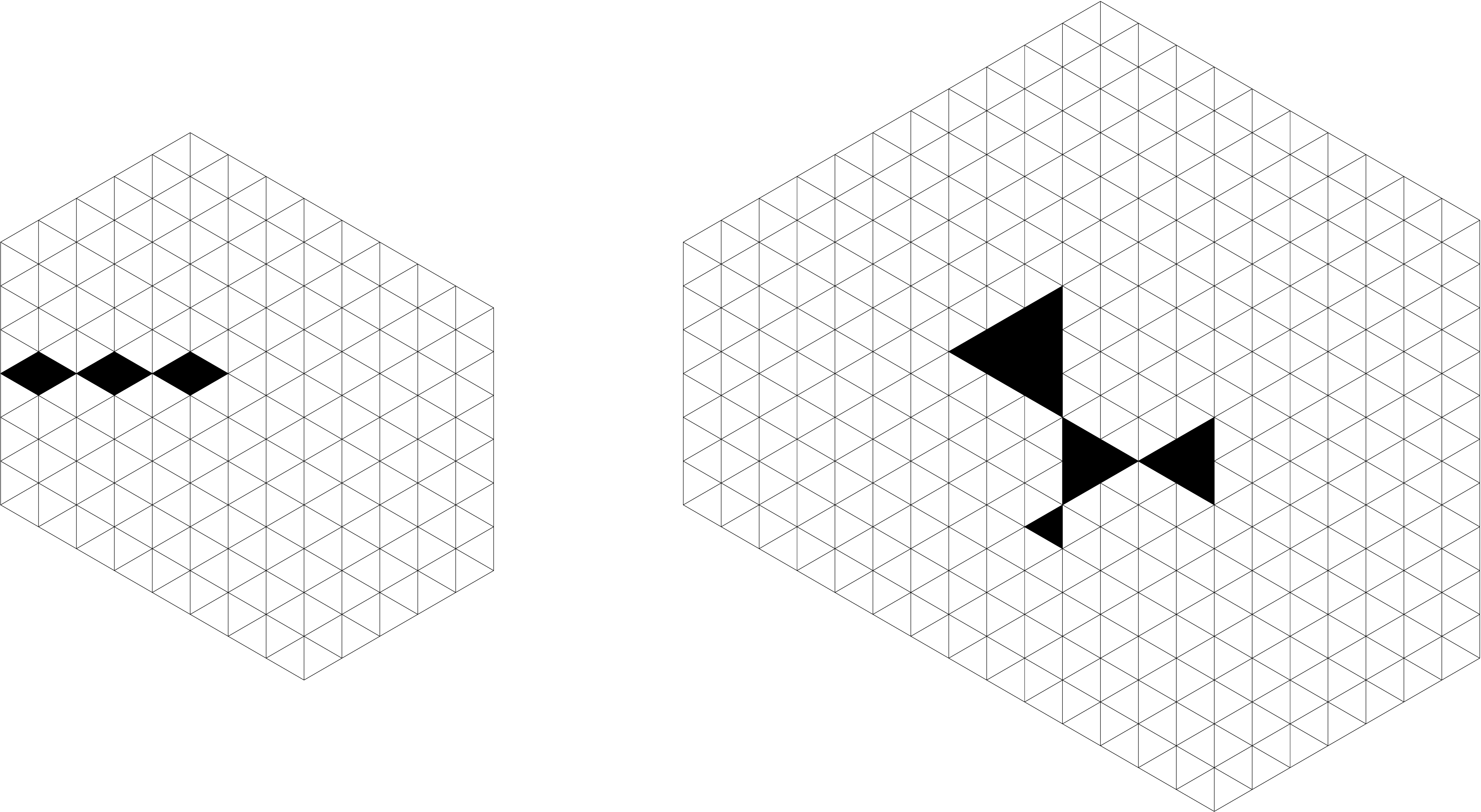}
    \caption{Examples of a hexagon with an intrusion (left) and a hexagon with a shamrock removed from its center (right). As shown in \cite{B2} and \cite{CK2013dual}, the number of lozenge tilings of each region is given by a simple product formula.}
    \label{faa}
\end{figure}

Consider a triangular lattice with one family of lattice lines vertical. Draw a centrally symmetric hexagon and delete an even number of left-justified unit triangles along the perpendicular bisector of the left side (see the left picture in Figure \ref{faa}). In \cite{B2}, the first author named such regions \textit{hexagons with intrusions} and counted the number of lozenge tilings of them.

In \cite{CK2013dual}, Ciucu and Krattenthaler considered a \textit{shamrock}, which consists of a core triangle and three triangles attached to each vertex of the core, and deleted it from the center of a hexagon (see the right picture in Figure \ref{faa}); such a region is called \textit{an S-cored hexagon}. They enumerated the number of lozenge tilings of the S-cored hexagons.

\begin{figure}
    \centering
    \includegraphics[width=0.7\textwidth]{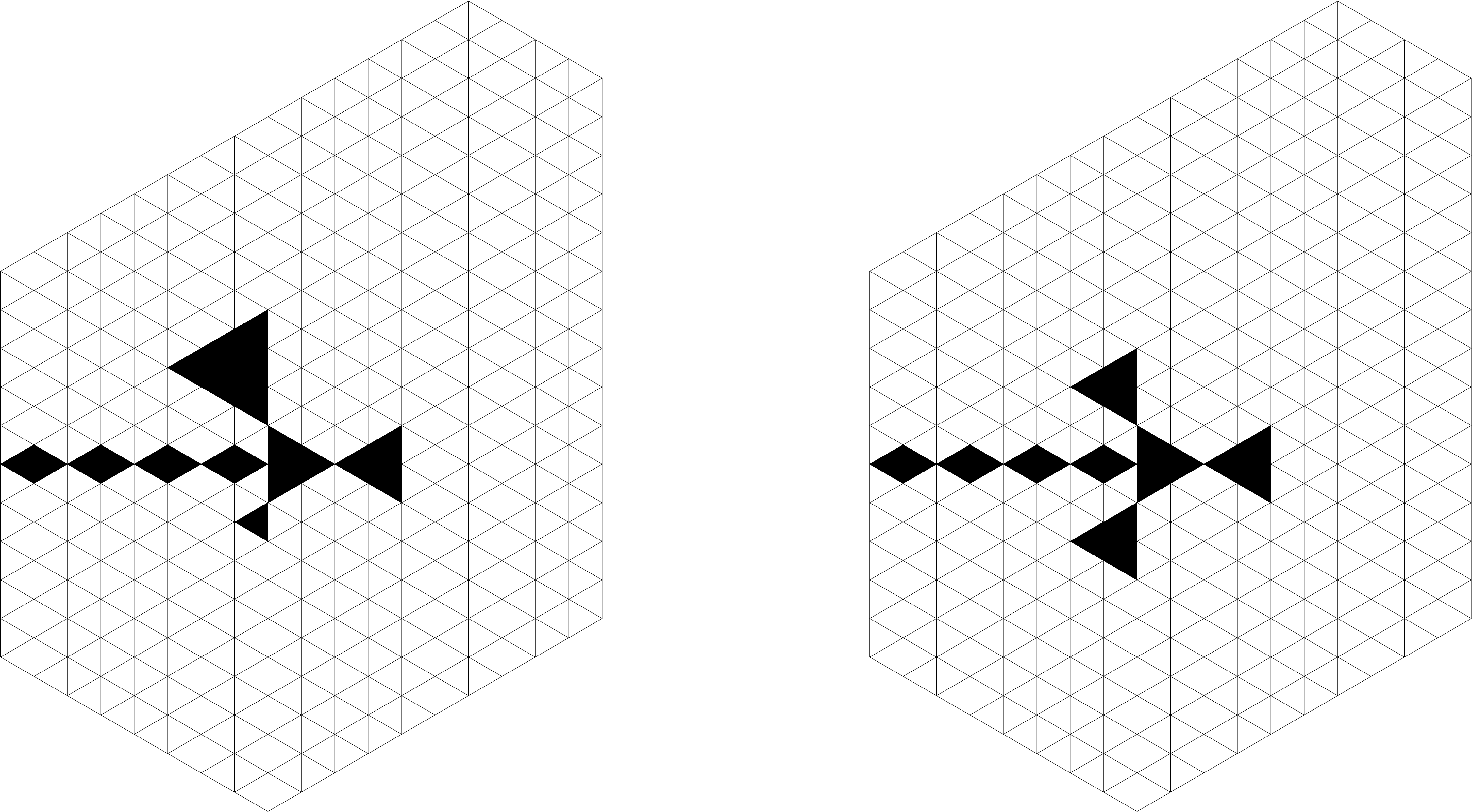}
    \caption{Examples of a hexagon with an intrusion and an asymmetric shamrock removed (left) and a hexagon with an intrusion and a symmetric shamrock removed (right).}
    \label{fab}
\end{figure}

The motivation of this paper is to delete both an intrusion and a shamrock from a hexagon so that the number of lozenge tilings of the resulting region is given by a simple product formula. According to our data, the number of tilings usually contains large prime factors, but if 
\begin{itemize}
        \item the shamrock is symmetric about the perpendicular bisector of the left side of the hexagon and
    \item the intrusion touches the shamrock,
\end{itemize}
then the number of lozenge tilings of the resulting region consists only of small prime factors (compare the two regions in Figure \ref{fab}). Giving a combinatorial explanation of this observation is one of the motivations for this paper.

To achieve our goal, we prove a more general statement, Theorem \ref{tba}. We consider a cyclically symmetric hexagon and delete a triangle determined by its three long diagonals. Then we further delete an intrusion and unit holes along three long diagonals from the punctured hexagon. Under a certain weight assignment on lozenges, we show that the ratio of the tiling generating functions of two such regions is given by a simple product formula. Using this result, we give a combinatorial explanation of why the number (or tiling generating function) of lozenge tilings of hexagonal regions with intrusions and symmetric shamrocks deleted is given by a simple product formula.

This paper is organized as follows. In Section \ref{sec:2}, we introduce several regions and state the main theorem in Theorem \ref{tba}. In Section \ref{sec:3}, after introducing some lemmas, we give a proof of the main theorem. In Section \ref{sec:4}, we apply the main theorem to give a combinatorial explanation of why the tiling generating functions of the hexagonal regions with intrusions and symmetric shamrocks removed are given by simple product formulas.

\section{Hexagonal regions  with intrusions and holes on three crossing lines}\label{sec:2}

In this paper, every region will be placed on the $(i,j)$-coordinate plane. Consider a region $R$ on a triangular grid with one family of grid lines vertical. We then draw a vertical line ($i$-axis) and a horizontal line ($j$-axis) so that the $j$-axis passes through vertices of the grid and we set the unit length of the $i$-axis on this plane equal to half the side length of the unit triangle. We will assume that all the $(i,j)$-planes in this paper are of this kind. A lozenge is \textit{horizontal} if its long diagonal is horizontal. For each horizontal lozenge in the region $R$, we assign a weight $\frac{q^{m}+q^{-m}}{2}$ if its center has $i$-coordinate $m$. For other (nonhorizontal) lozenges, we assign a weight $1$ to them. Given a lozenge tiling of $R$, \textit{the weight of the tiling} is the product of the weights of all lozenges that constitute the tiling and \textit{the tiling generating function} of the region $R$ is the sum of weights of all its tilings. The tiling generating function of $R$ under this weight assignment on lozenges is denoted by $\M_{q}(R)$. As can be seen from the definition, once a region is placed on the $(i,j)$-coordinate plane, its tiling generating function is well-defined. In the rest of this paper, we will introduce several regions and put them on the $(i,j)$-coordinate plane. Then the tiling generating functions of these regions are defined in this way (except in Lemma \ref{tca}).

\begin{figure}
    \centering
    \includegraphics[width=1\textwidth]{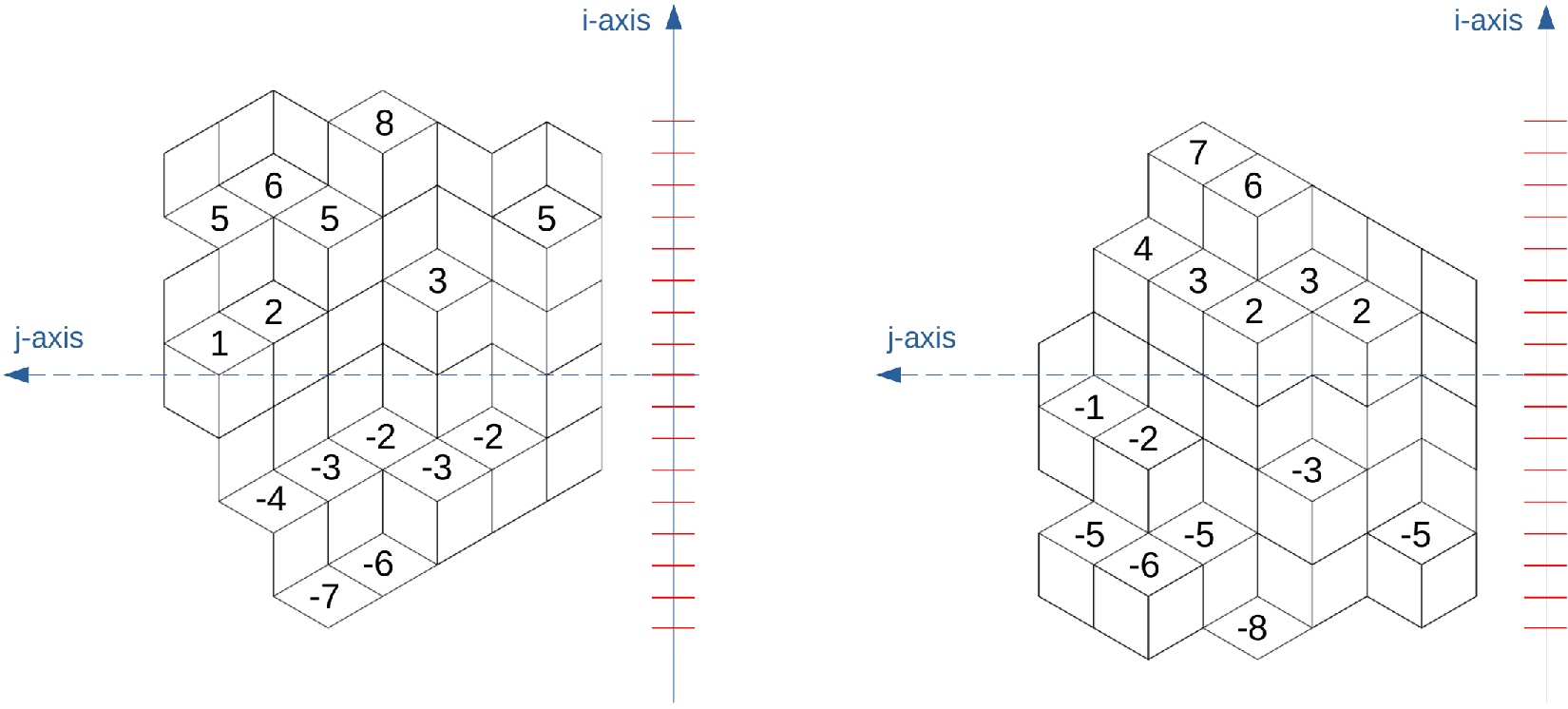}
    \caption{A region (left) and its mirror image (right) on the $(i,j)$-coordinate planes and their lozenge tilings. The lozenges marked by an integer $m$ are weighted by $\frac{q^{m}+q^{-m}}{2}$ and other lozenges with no mark are weighted by $1$. These two regions are mirror images of each other and thus have the same tiling generating functions.}
    \label{fbz}
\end{figure}

One important property of this tiling generating function is the following: for any region $R$, let $R'$ be the mirror image of $R$ about the $j$-axis. Then we have $\M_{q}(R)=\M_{q}(R')$. This is because a horizontal lozenge whose $i$-coordinate is $m$ has the same weight as its mirror image (because the center of the mirror image has $i$-coordinate $-m$ and thus the mirror image is weighted by $\frac{q^{-m}+q^{m}}{2}=\frac{q^{m}+q^{-m}}{2}$. See the two pictures in Figure \ref{fbz}). This property will be used in Section \ref{sec:3} when we prove the main theorem (Theorem \ref{tba}).

For any nonnegative integers $n$, $x$ and sets $A_1,A_2,\ldots,A_6,B_1,B_2,\ldots,B_6,C_1,C_2,\ldots,C_6\subseteq [n]\coloneqq\{1,\ldots,n\}$ such that $(A_{i}\cup B_{i})\cap C_{i}=\varnothing$ for $i=1,\ldots,6$, we set $\mathbf{A}:=(A_1,A_2,\ldots,A_6)$, $\mathbf{B}:=(B_1,B_2,\ldots,B_6)$, $\mathbf{C}:=(C_1,C_2,\ldots,C_6)$ and define \textit{a snowflake region} $H_{n, x}(\mathbf{A},\mathbf{B},\mathbf{C})$ as follows. The snowflake region was first introduced in \cite{B1} (with $C_{i}=\varnothing$ for all $i$) and also appeared in \cite{L26} in this form. We use a slightly different indexing from that in \cite{B1,L26}, as it makes the proof much cleaner.

\begin{figure}
    \centering
    \includegraphics[width=1\textwidth]{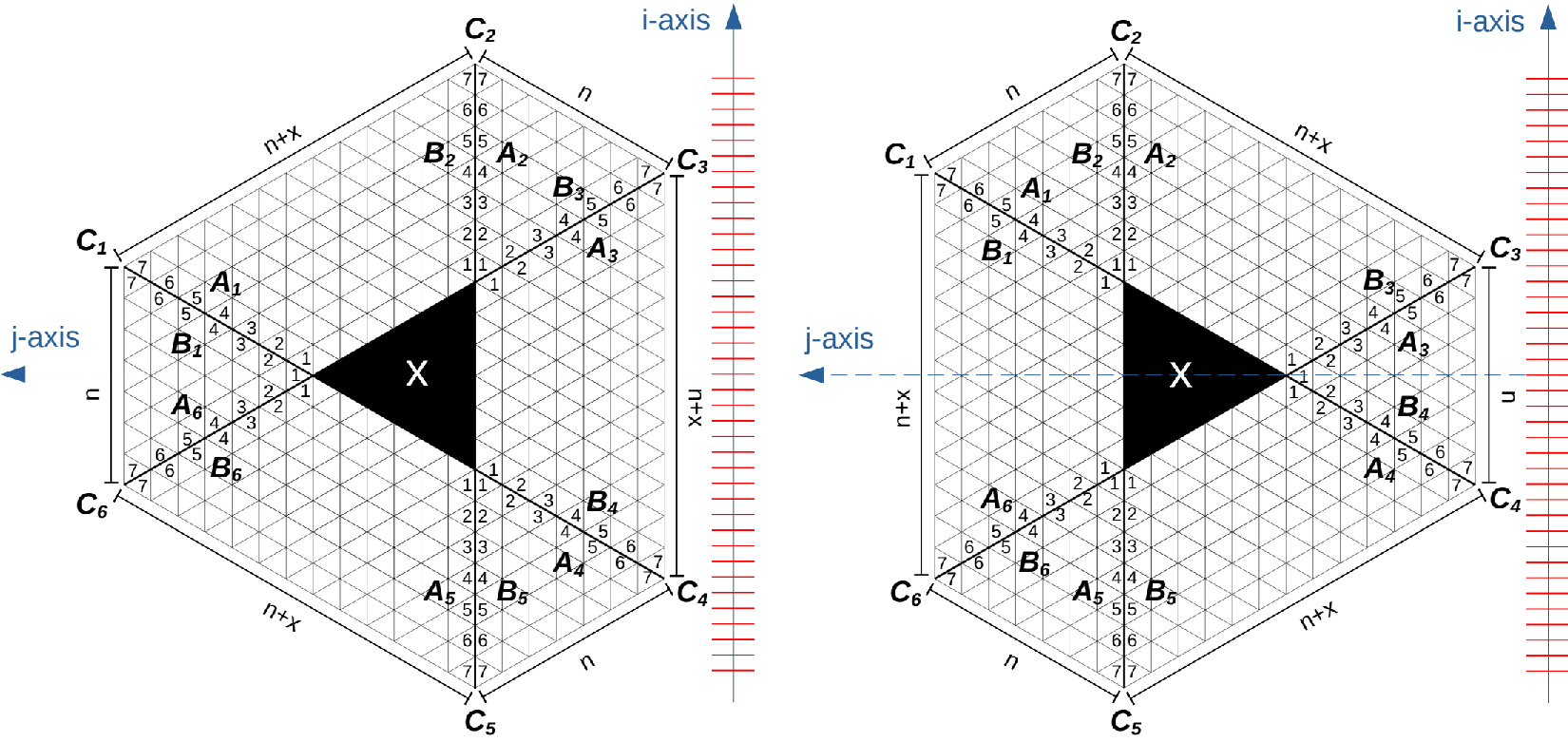}
    \caption{Pictures of $H_{n,x}$ (left) and $\overline{H}_{n,x}$ (right) that illustrate the portion of the regions occupied by each set. Here, $n=7$ and $x=6$.}
    \label{fba}
\end{figure}

We draw a hexagon with sides of length $n, n+x, n, n+x, n, \text{ and } n+x$ clockwise from the left. Then we draw three long diagonals of the hexagon and remove the central (left-pointing) triangle of side length $x$ determined by the three diagonals. We denote this region by $H_{n,x}$. We call the removed central triangle a \textit{core} of $H_{n,x}$. A part of the long diagonal of length $n$, which joins
\begin{itemize}
    \item the top left vertex of the hexagon and a vertex of the core, is denoted by $\ell_{1}$,
    \item the top vertex of the hexagon and a vertex of the core, is denoted by $\ell_{2}$,
    \item the top right vertex of the hexagon and a vertex of the core, is denoted by $\ell_{3}$,
    \item the bottom right vertex of the hexagon and a vertex of the core, is denoted by $\ell_{4}$,
    \item the bottom vertex of the hexagon and a vertex of the core, is denoted by $\ell_{5}$, and
    \item the bottom left vertex of the hexagon and a vertex of the core, is denoted by $\ell_{6}$, respectively.
\end{itemize}
We then label unit segments on $\ell_{1},\ldots,\ell_{6}$ by $1,\ldots,n$ from the inside out, as indicated in Figure \ref{fba} (see the left picture). We now delete some unit triangles adjacent to $\ell_{1},\ldots,\ell_{6}$ and put some barriers\footnote{A unit segment on a triangular grid is called a \textit{barrier} if covering it by a lozenge is prohibited. Throughout this paper, barriers are marked by red unit segments.} on $\ell_{1},\ldots,\ell_{6}$ as follows.
\begin{itemize}
    \item For $i=1,3,5$, we delete every left-pointing unit triangle with one side on $\ell_{i}$ and labeled by an element in $A_{i}$, every right-pointing unit triangle with one side on $\ell_{i}$ and labeled by an element in $B_{i}$, and put barriers on the unit segments on $\ell_{i}$ labeled by elements in $C_{i}$.
    \item For $i=2,4,6$, we delete every right-pointing unit triangle with one side on $\ell_{i}$ and labeled by an element in $A_{i}$, every left-pointing unit triangle with one side on $\ell_{i}$ and labeled by an element in $B_{i}$, and put barriers on the unit segments on $\ell_{i}$ labeled by elements in $C_{i}$.
\end{itemize}
We denote the resulting region by $H_{n, x}(\mathbf{A},\mathbf{B},\mathbf{C})$ and we call it \textit{a snowflake region}.

\begin{figure}
    \centering
    \includegraphics[width=1\textwidth]{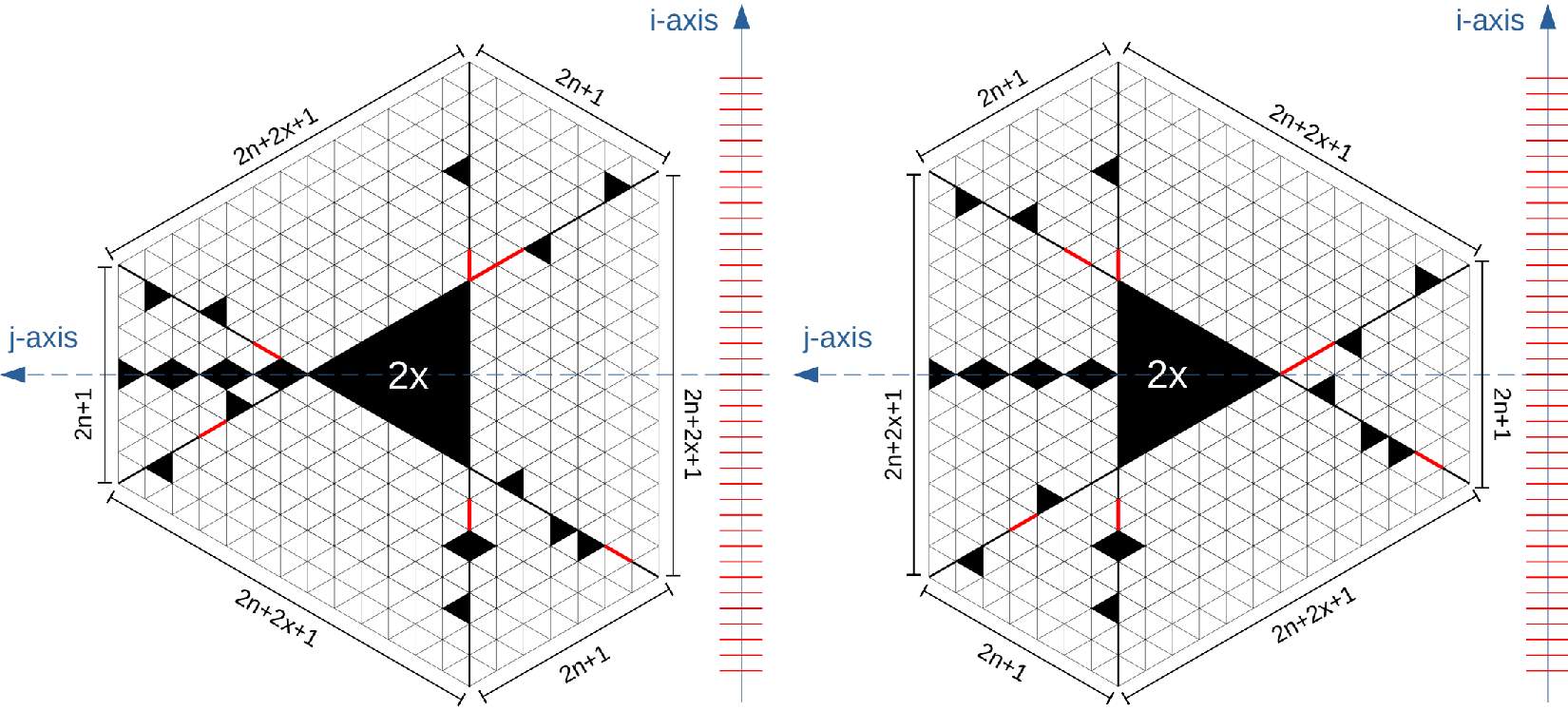}
    \caption{$H_{2n+1, 2x}^{i}(\mathbf{A},\mathbf{B},\mathbf{C})$ (left) and $\overline{H}_{2n+1, 2x}^{i}(\mathbf{A},\mathbf{B},\mathbf{C})$ (right) with $n=3$, $x=3$, $A_1=\{4\}$, $A_2=\varnothing$, $A_3=\{3\}$, $A_4=\{4,5\}$, $A_5=\{3,5\}$, $A_6=\{3\}$, $B_1=\{6\}$, $B_2=\{4\}$, $B_3=\{6\}$, $B_4=\{2\}$, $B_5=\{3\}$, $B_6=\{6\}$, $C_1=\{2\}$, $C_2=\{1\}$, $C_3=\{1,2\}$, $C_4=\{6\}$, $C_5=\{2\}$, and $C_6=\{4\}$ on the $(i,j)$-planes.}
    \label{fbb}
\end{figure}

\begin{figure}
    \centering
    \includegraphics[width=1\textwidth]{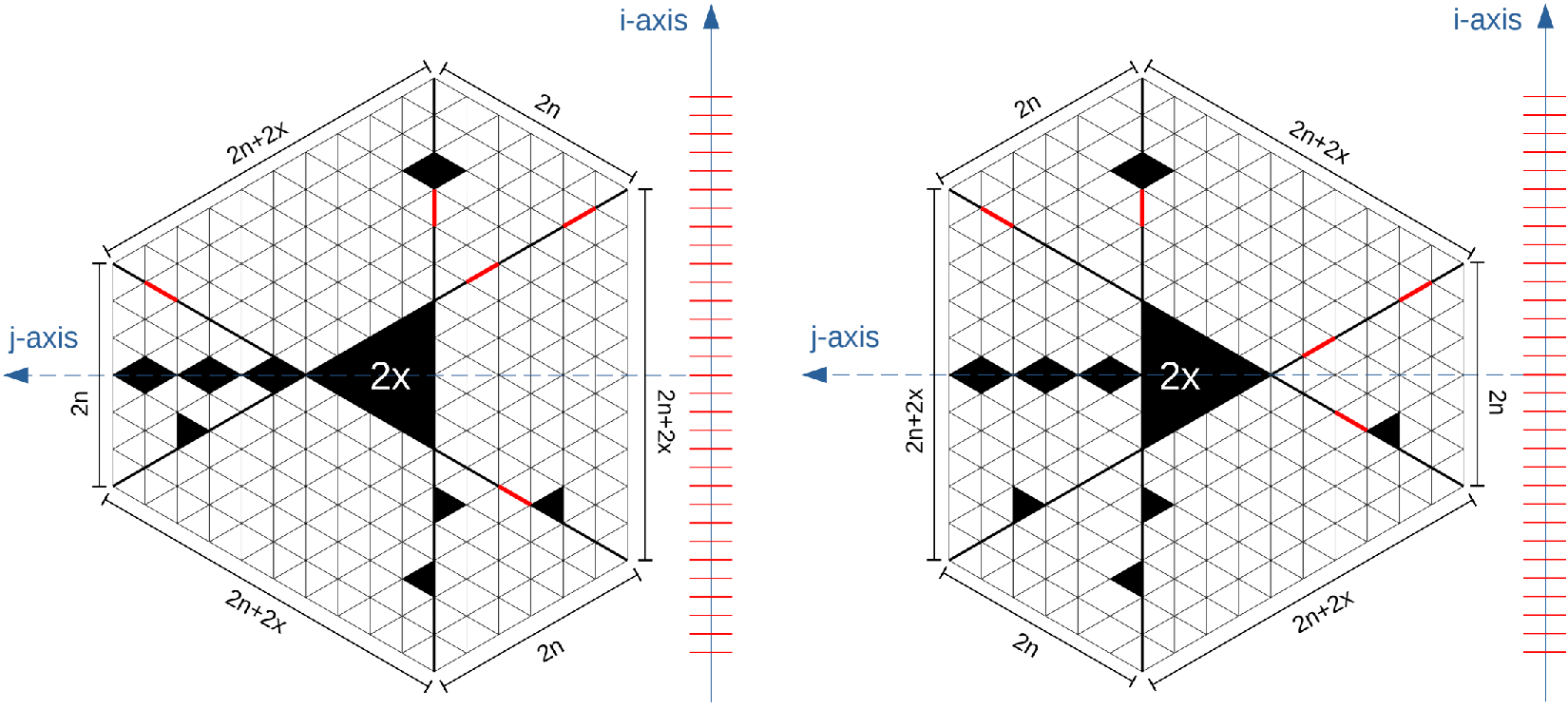}
    \caption{$H_{2n,2x}^{i}(\mathbf{A},\mathbf{B},\mathbf{C})$ (left) and $\overline{H}_{2n,2x}^{i}(\mathbf{A},\mathbf{B},\mathbf{C})$ (right) with $n=3$, $x=2$, $A_1=\varnothing$, $A_2=\{4\}$, $A_3=\varnothing$, $A_4=\varnothing$, $A_5=\{4\}$, $A_6=\{4\}$, $B_1=\varnothing$, $B_2=\{4\}$, $B_3=\varnothing$, $B_4=\{4\}$, $B_5=\{2\}$, $B_6=\varnothing$, $C_1=\{5\}$, $C_2=\{3\}$, $C_3=\{2,5\}$, $C_4=\{3\}$, $C_5=\varnothing$, and $C_6=\varnothing$ on the $(i,j)$-planes.}
    \label{fbc}
\end{figure}

Now we define \textit{a snowflake region with an intrusion}, denoted by $H_{n, x}^{i}(\mathbf{A},\mathbf{B},\mathbf{C})$, as follows: from a snowflake region $H_{n,x}(\mathbf{A},\mathbf{B},\mathbf{C})$, consider the perpendicular bisector of the left side. We then delete $n$ unit triangles on the bisector that lie between the left side of $H_{n,x}(\mathbf{A},\mathbf{B},\mathbf{C})$ and its core. The resulting region is denoted by $H_{n, x}^{i}(\mathbf{A},\mathbf{B},\mathbf{C})$ and we call it a snowflake region with an intrusion. We call the collection of $n$ deleted unit triangles an \textit{intrusion} of $H_{n,x}^{i}(\mathbf{A},\mathbf{B},\mathbf{C})$ (see the left pictures in Figures \ref{fbb} and \ref{fbc}).

The counterpart regions, $\overline{H}_{n,x}(\mathbf{A},\mathbf{B},\mathbf{C})$ and $\overline{H}_{n,x}^{i}(\mathbf{A},\mathbf{B},\mathbf{C})$, are defined similarly. We first draw a hexagon with sides of length $n+x, n, n+x, n, n+x, \text{ and } n,$ clockwise from the left. Then we draw three long diagonals of the hexagon and remove the central (right-pointing) triangle of side length $x$ that is determined by the three diagonals. We denote this region by $\overline{H}_{n,x}$ and call the removed central triangle a \textit{core} of $\overline{H}_{n,x}$. The region $\overline{H}_{n,x}(\mathbf{A},\mathbf{B},\mathbf{C})$ is obtained from $\overline{H}_{n,x}$ by deleting some unit triangles and putting some barriers, following the same criteria as in the construction of the region $H_{n,x}(\mathbf{A},\mathbf{B},\mathbf{C})$ (see the right picture in Figure \ref{fba}). The region $\overline{H}_{n,x}^{i}(\mathbf{A},\mathbf{B},\mathbf{C})$ is then obtained from $\overline{H}_{n,x}(\mathbf{A},\mathbf{B},\mathbf{C})$ by removing $n$ unit triangles on the perpendicular bisector of the left side that lie between the left side of the region and its core (see the right pictures in Figures \ref{fbb} and \ref{fbc}).

To consider their tiling generating functions, we put the region $H_{n,x}^{i}(\mathbf{A},\mathbf{B},\mathbf{C})$ on the $(i,j)$-coordinate plane so that the $j$-axis is the perpendicular bisector of the left side of the region (the left pictures in Figures \ref{fbb} and \ref{fbc} illustrate how we put the region on the coordinate plane). As introduced earlier, we use the notation $\M_{q}(H_{n,x}^{i}(\mathbf{A},\mathbf{B},\mathbf{C}))$ to denote the tiling generating function of $H_{n,x}^{i}(\mathbf{A},\mathbf{B},\mathbf{C})$. The tiling generating function $\M_{q}(\overline{H}_{n,x}^{i}(\mathbf{A},\mathbf{B},\mathbf{C}))$ is defined in the same way (see the right pictures in Figures \ref{fbb} and \ref{fbc}). Note that if we set $q=1$ in the tiling generating functions, then every tiling has weight $1$ (because $\frac{1^{i}+1^{-i}}{2}=1$ for all $i$) and thus we recover the number of lozenge tilings of the regions.

Let $R$ (and $L$) be the multiset that consists of all elements of the six sets $A_2, A_4, A_6, B_1, B_3 \text{ and } B_5$ (and the six sets $A_1, A_3, A_5, B_2, B_4, \text{ and } B_6$). Also, let $R_{v}$ (and $L_{v}$) be the multiset that consists of all elements of the two sets $A_2$ and $B_5$ (and the two sets $A_5$ and $B_2$). The multiset $R$ (and $L$) consists of the positions of the removed right-pointing (and left-pointing) unit triangles on the region, and the multiset $R_{v}$ (and $L_{v}$) consists of the positions of the removed right-pointing (and left-pointing) unit triangles on the vertical long diagonal of the region. Our main theorem concerns the case when the core of the hexagon has even side length (i.e., $x$ is even). To make our regions well-defined\footnote{The first assumption is needed because unit triangles labeled by $1\in A_{6}$ and $1\in B_{1}$ are already deleted in $H_{n,x}^{i}(\mathbf{A},\mathbf{B},\mathbf{C})$. The other five assumptions are also needed; otherwise, a deleted unit triangle is labeled more than once in one of the two regions $H_{n,x}^{i}(\mathbf{A},\mathbf{B},\mathbf{C})$ and $\overline{H}_{n,x}^{i}(\mathbf{A},\mathbf{B},\mathbf{C})$.}, we will additionally assume that $1\notin A_{6}\cup B_{1}$ and $1\notin A_{i-1}\cap B_{i}$ for $i=2,3,\ldots,6$. It turns out that the ratio between the tiling generating functions of the two regions $H_{n, 2x}^{i}(\mathbf{A},\mathbf{B},\mathbf{C})$ and $\overline{H}_{n, 2x}^{i}(\mathbf{A},\mathbf{B},\mathbf{C})$ is given by a simple product formula.

Adopting the following notations is useful to simplify the results. Let $\langle n\rangle_q:=\frac{q^n-q^{-n}}{q-q^{-1}}$ and $\langle n\rangle_q!:=\langle 1\rangle_q\langle 2\rangle_q\cdots\langle n\rangle_q$ for a positive integer $n$. We also define $\langle n\rangle_q^+:=\frac{q^n+q^{-n}}{2}$. Note that $\langle n\rangle_{q}\rightarrow n$ as $q\rightarrow1$, so one can consider $\langle n\rangle_q$ as a $q$-analogue of an integer $n$. We also consider the $q$-analogue of the Pochhammer symbol, denoted by $\langle a\rangle_{q,n}$, as follows. For any positive integer $a$ and any nonnegative integer $n$: 
\begin{equation*}
    \langle a\rangle_{q,n}:=
    \begin{cases}
        \langle a\rangle_{q}\langle a+1\rangle_{q}\cdots\langle a+n-1\rangle_{q}  & \text{if $n$ is positive,}\\
        1                    & \text{if $n$ is $0$.}
    \end{cases}
\end{equation*}

Similarly, we define $\langle a\rangle_{q,n}^{+}$ as follows:
\begin{equation*}
    \langle a\rangle_{q,n}^{+}:=
    \begin{cases}
        \langle a\rangle_{q}^{+}\langle a+1\rangle_{q}^{+}\cdots\langle a+n-1\rangle_{q}^{+}  & \text{if $n$ is positive,}\\
        1                    & \text{if $n$ is $0$.}
    \end{cases}
\end{equation*}

\begin{thm}\label{tba}
Let $n$ and $x$ be nonnegative integers. Suppose $A_1,A_2,\ldots,A_6,$ $B_1,B_2,\ldots,B_6,$ $C_1,C_2,\ldots,C_6\subseteq [n]$ satisfy $(A_{i}\cup B_{i})\cap C_{i}=\varnothing$ for $i=1,\ldots,6$, $1\notin A_{6}\cup B_{1}$ and $1\notin A_{i-1}\cap B_{i}$ for $i=2,3,\ldots,6$. If $\M_{q}(H_{n, 2x}^{i}(\mathbf{A},\mathbf{B},\mathbf{C}))\neq 0$, then
\begin{equation}\label{eba}
    \frac{\M_{q}(\overline{H}_{n, 2x}^{i}(\mathbf{A},\mathbf{B},\mathbf{C}))}{\M_{q}(H_{n, 2x}^{i}(\mathbf{A},\mathbf{B},\mathbf{C}))}=\frac{\displaystyle\prod_{i=1}^{n}\langle i\rangle_{q,2x}}{\Bigg(\displaystyle\prod_{i=1}^{\lfloor n/2\rfloor}\langle 2i\rangle_{q,2x}\Bigg)^{2}}\cdot\frac{\displaystyle\prod_{r\in R}\langle r\rangle_{q,2x}}{\displaystyle\prod_{l\in L}\langle l\rangle_{q,2x}}\cdot\frac{\displaystyle\prod_{r\in R_{v}}\langle r\rangle_{q,2x}^{+}}{\displaystyle\prod_{l\in L_{v}}\langle l\rangle_{q,2x}^{+}}.
\end{equation}
\end{thm}


\section{Proof of Theorem \ref{tba}}\label{sec:3}

To prove Theorem \ref{tba}, we need two lemmas concerning the ratio between the tiling generating functions of two related regions.

\begin{figure}
    \centering
    \includegraphics[width=0.8\textwidth]{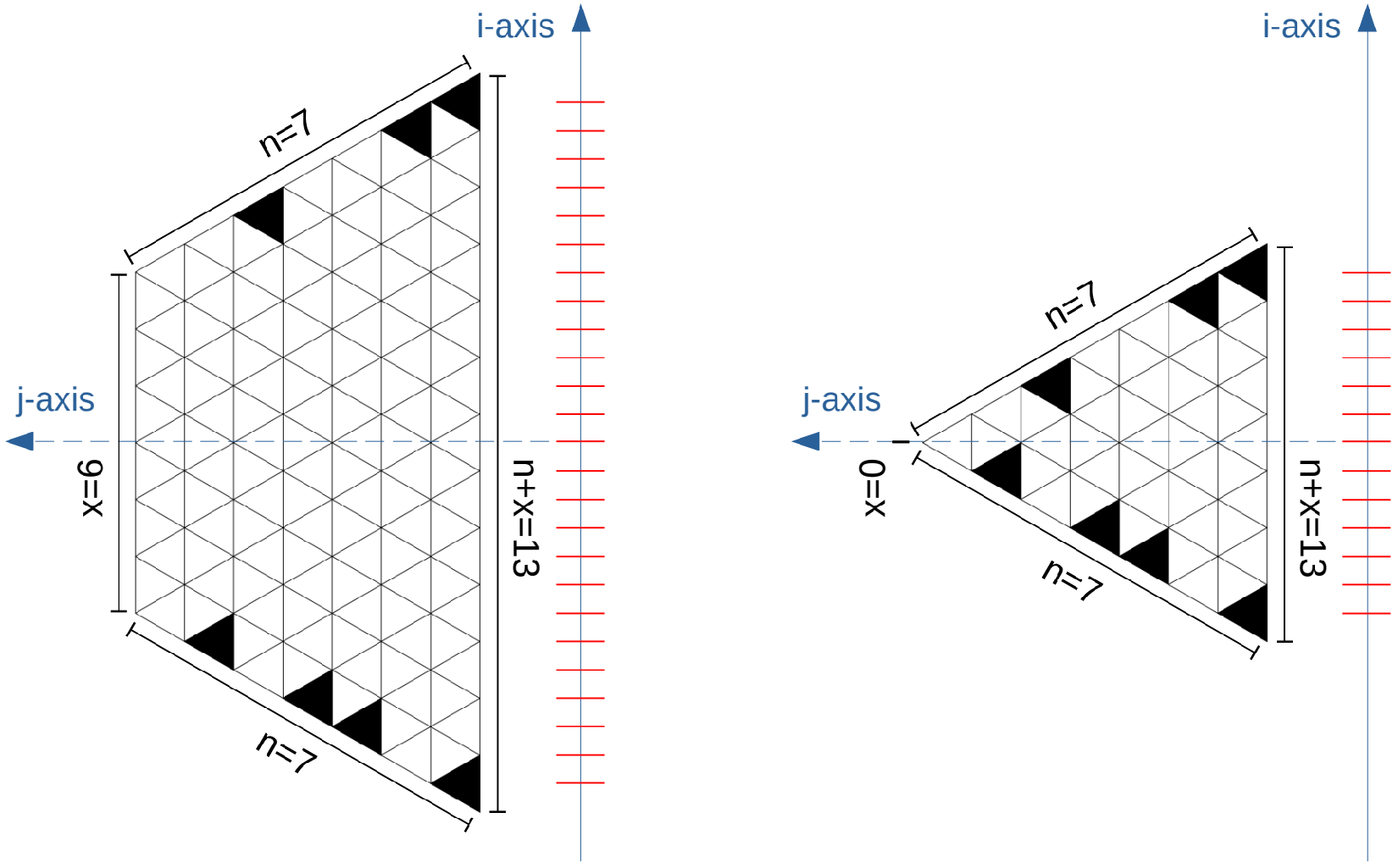}
    \caption{$T_{7,6}(A,B)$ (left) and $T_{7,0}(A,B)$ (right) on the $(i,j)$-plane, where $A=\{2,4,5,7\}$ and $B=\{3,6,7\}$.}
    \label{fca}
\end{figure}

For any nonnegative integers $n,x$ and two sets $A,B \subseteq [n]$, we define a region $T_{n,x}(A,B)$. To do that, we first consider a trapezoid region with sides of length $x$, $n$, $n+x$, and $n$ clockwise from the left on the triangular grid. We denote this region by $T_{n,x}$. We then label the unit segments on the bottom and the top side by $1,2,\ldots,n$ from left to right. The region $T_{n,x}(A,B)$ is then obtained from $T_{n,x}$ by deleting left-pointing unit triangles whose bottom-left side is labeled by elements from the set $A$ or whose top-left side is labeled by elements from the set $B$ (see the pictures in Figure \ref{fca}). Now, we make two different weight assignments on the lozenges in this region. 

\textbf{Weight 1:}
We put the region $T_{n,x}(A,B)$ on the $(i,j)$-coordinate plane so that the $j$-axis cuts through the midpoints of the left and the right sides of the boundary trapezoid. If the center of the horizontal lozenge has $i$-coordinate $m$, we assign a weight $\frac{Xq^{m}+Yq^{-m}}{2}$ to the lozenge, and we assign a weight $1$ to all the nonhorizontal lozenges (see the two pictures in Figure \ref{fca}).

\begin{figure}
    \centering
    \includegraphics[width=0.8\textwidth]{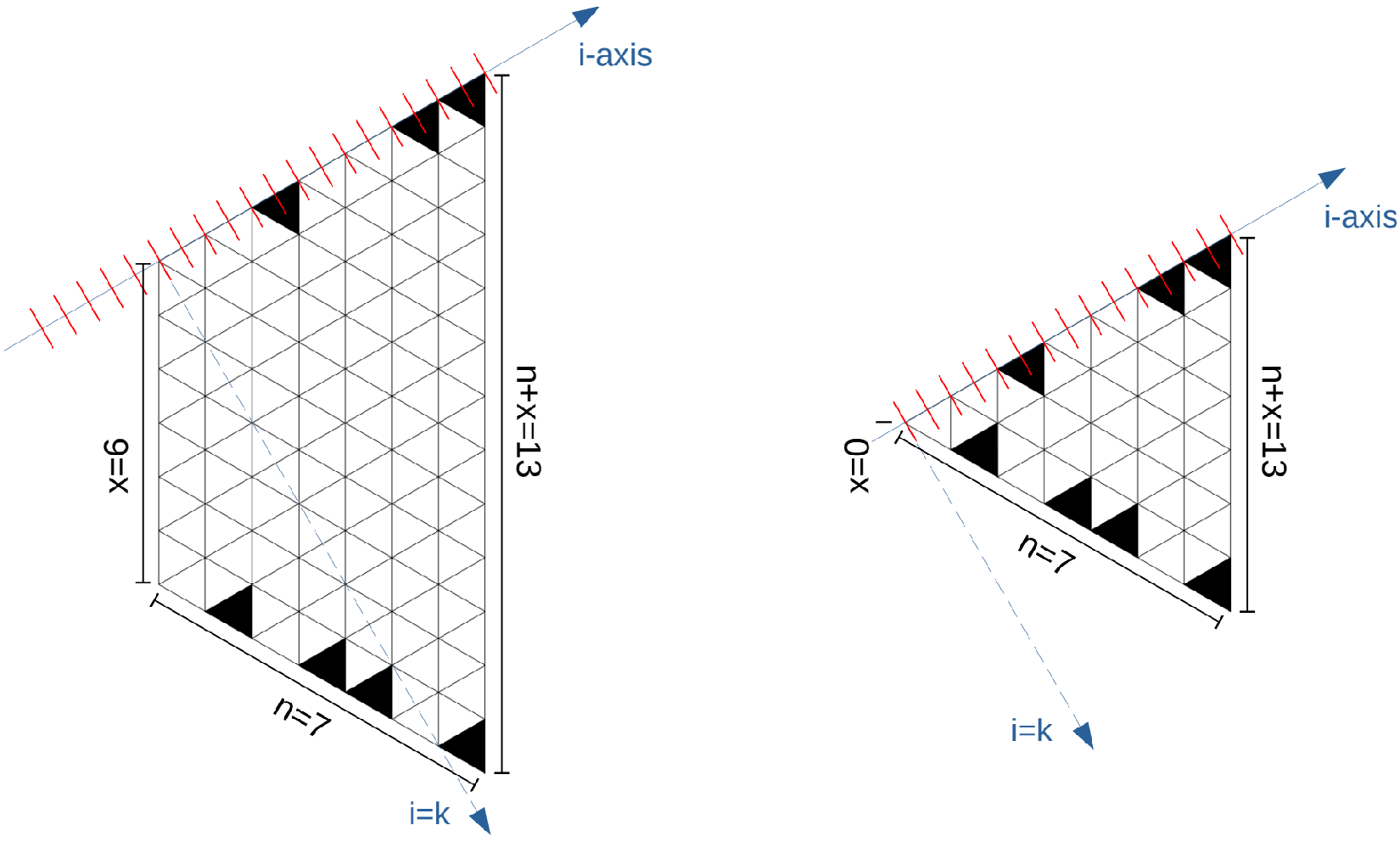}
    \caption{$T_{7,6}(A,B)$ (left) and $T_{7,0}(A,B)$ (right) on the $(i,j)$-plane, where $A=\{2,4,5,7\}$ and $B=\{3,6,7\}$. Compare the position of the $i$-axis with Figure \ref{fca}.}
    \label{fcb}
\end{figure}

\textbf{Weight 2:}
We put the region $T_{n,x}(A,B)$ on the $(i,j)$-coordinate plane so that the coordinates of the top left and the top right vertices of the trapezoid are $(k,0)$ and $(2n+k,0)$, respectively. Note that 1) the top side of the trapezoid is contained in the $i$-axis and 2) the line $i=k$ is perpendicular to the top side and passes through the top left vertex. For a lozenge whose long diagonal is parallel to the line $i=k$, we assign a weight $\frac{Xq^{m}+Yq^{-m}}{2}$ to the lozenge if the center of the lozenge has $i$-coordinate $m$. We assign a weight $1$ to all the other lozenges (see the two pictures in Figure \ref{fcb}).

We denote the tiling generating functions of the region $T_{n,x}(A,B)$ under these two weights by $\M_{(q,X,Y),\uparrow}(T_{n,x}(A,B))$ and $\M_{(q,X,Y),\nearrow,k}(T_{n,x}(A,B))$, respectively\footnote{The directions of the arrows in the notation indicate the directions of the positive $i$-axis.}. The first lemma concerns the ratio between the tiling generating functions of the two regions $T_{n,x}(A,B)$ and $T_{n,0}(A,B)$ under these two weight assignments. In the proof of Theorem \ref{tba}, we only need special cases of these weights. More precisely, we only need the results when $X=Y=1$ and $k=x$ (for Weight 2). We set $\M_{q,\uparrow}(T_{n,x}(A,B)):=\M_{(q,1,1),\uparrow}(T_{n,x}(A,B))$ and $\M_{q,\nearrow}(T_{n,x}(A,B)):=\M_{(q,1,1),\nearrow,x}(T_{n,x}(A,B))$.

\begin{lemma}\label{tca}
The tileability of $T_{n,x}(A,B)$ does not depend on $x$. Furthermore, when the regions have tilings, we have
\begin{equation}\label{eca}
\begin{aligned}
    \frac{\M_{(q,X,Y),\uparrow}(T_{n,x}(A,B))}{\M_{(q,X,Y),\uparrow}(T_{n,0}(A,B))}=\frac{\displaystyle\prod_{a\in A}\langle a\rangle_{q,x}\prod_{b\in B}\langle b\rangle_{q,x}}{\displaystyle\prod_{i=1}^{n}\langle i\rangle_{q,x}}
\end{aligned}
\end{equation}
and
\begin{equation}\label{ecb}
    \frac{\M_{(q,X,Y),\nearrow,k}(T_{n,x}(A,B))}{\M_{(q,X,Y),\nearrow,k}(T_{n,0}(A,B))}=\Bigg[\prod_{b\in B}\prod_{t=1}^{x}\frac{(Xq^{k+b-t}+Yq^{-k-b+t})}{2}\Bigg]\cdot\frac{\displaystyle\prod_{a\in A}\langle a\rangle_{q,x}\prod_{b\in B}\langle b\rangle_{q,x}}{\displaystyle\prod_{i=1}^{n}\langle i\rangle_{q,x}}.
\end{equation}
In particular, if $X=Y=1$ and $k=x$, then
\begin{equation}\label{ecc}
\begin{aligned}
    \frac{\M_{q,\uparrow}(T_{n,x}(A,B))}{\M_{q,\uparrow}(T_{n,0}(A,B))}=\frac{\displaystyle\prod_{a\in A}\langle a\rangle_{q,x}\prod_{b\in B}\langle b\rangle_{q,x}}{\displaystyle\prod_{i=1}^{n}\langle i\rangle_{q,x}}
\end{aligned}
\end{equation}
and
\begin{equation}\label{ecd}
    \frac{\M_{q,\nearrow}(T_{n,x}(A,B))}{\M_{q,\nearrow}(T_{n,0}(A,B))}=\frac{\displaystyle\prod_{a\in A}\langle a\rangle_{q,x}\prod_{b\in B}\Big[\langle b\rangle_{q,x}\langle b\rangle_{q,x}^{+}\Big]}{\displaystyle\prod_{i=1}^{n}\langle i\rangle_{q,x}}.
\end{equation}
\end{lemma}
The above lemma is proved by the second author in \cite{lai2022ratio} and \cite{L26}. More precisely, \eqref{eca} and \eqref{ecb} are equivalent reformulations of \cite[Theorem 1.1]{lai2022ratio} and \cite[Lemma 4.3]{L26}, respectively, obtained after a straightforward algebraic manipulation.

\begin{figure}
    \centering
    \includegraphics[width=0.8\textwidth]{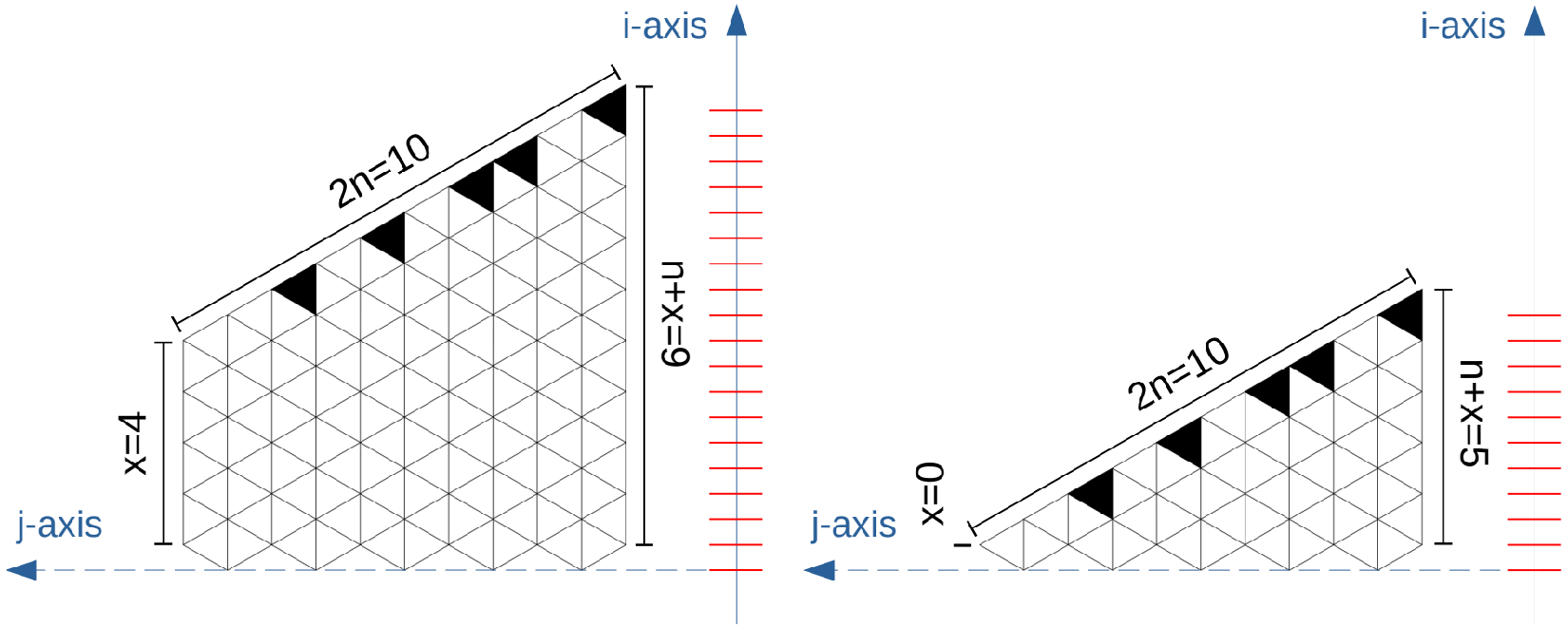}
    \caption{$Q_{5,4}(\{3,5,7,8,10\})$ (left) and $Q_{5,0}(\{3,5,7,8,10\})$ (right).}
    \label{fcc}
\end{figure}

The second lemma concerns the region $Q_{n,x}(A)$, which is almost the half of the region $H_{2n,2x}(A,A)$, defined as follows. From any point on a triangular grid, we move $x$ units to the north, $2n$ units to the northeast, and $n+x$ units to the south along the lattice line. Then we move $2n$ units to the west and return to the initial point along a zigzag lattice line, alternating southwest and northwest directions (see the boundaries of the regions in Figure \ref{fcc}). The path that we just described determines a region, and we denote it by $Q_{n,x}$. We then label the unit segments on the top side of $Q_{n,x}$ by $1,2,\ldots,2n$ from left to right. $Q_{n,x}(A)$ is then obtained from $Q_{n,x}$ by deleting left-pointing unit triangles whose top-left side is labeled by the elements of the set $A\subseteq[2n]$ (see the pictures in Figure \ref{fcc}).

We put the region $Q_{n,x}(A)$ on the $(i,j)$-coordinate plane so that the $j$-axis passes through all the bottommost vertices of the region as shown in Figure \ref{fcc}. We then assign weights to the lozenges in the region as introduced at the beginning of Section \ref{sec:2}: if the center of the horizontal lozenge has $i$-coordinate $m$, we assign a weight $\frac{q^{m}+q^{-m}}{2}$ to the lozenge, and we assign a weight $1$ to all nonhorizontal lozenges. Let $\M_{q}(Q_{n,x}(A))$ be the tiling generating function of $Q_{n,x}(A)$ under this weight assignment. The second lemma provides the ratio between the tiling generating functions of the two regions $Q_{n,x}(A)$ and $Q_{n,0}(A)$.

\begin{lemma}\label{tcb}
The tileability of $Q_{n,x}(A)$ does not depend on $x$. Furthermore, when the regions have tilings, we have
\begin{equation}\label{ece}
    \frac{\M_{q}(Q_{n,x}(A))}{\M_{q}(Q_{n,0}(A))}=\frac{\displaystyle\prod_{a\in A}\langle a+1\rangle_{q,2x}}{\displaystyle\prod_{i=1}^{n}\langle 2i\rangle_{q,2x}}.
    \end{equation}
\end{lemma}
This lemma is an equivalent reformulation of \cite[Theorem 1.3]{lai2022ratio} obtained after a straightforward algebraic manipulation.

Using Lemmas \ref{tca} and \ref{tcb}, we now give a proof of Theorem \ref{tba}. For any set $X\subset \mathbb{R}$ and a real number $r$, let $X+r:=\{x+r\mid x\in X\}$. Also, for any sets $X$, $Y\subset \mathbb{R}$ and a real number $r$, let $X\cup Y+r:=(X\cup Y)+r$. For any region $R$, a lozenge-shaped subregion is called \textit{a forced lozenge} if it is always covered by a lozenge in all tilings of $R$. If we denote the forced lozenge by $F$ and its weight by $\wt(F)$, then the tiling generating functions of $R$ and $R\setminus F$ (denote them by $\M_{q}(R)$ and $\M_{q}(R\setminus F)$, respectively) satisfy the following simple relation: $\M_{q}(R)=\M_{q}(R\setminus F)\cdot\wt(F)$. In particular, if the forced lozenge is weighted by $1$, then the tiling generating function is unchanged after deleting it from the region. In this paper, we mark forced lozenges in blue.

\begin{proof}[Proof of Theorem \ref{tba}]
We first prove this theorem when $n$ is odd. In this case, we need to prove the following:
\begin{equation}\label{ebb}
    \frac{\M_{q}(\overline{H}_{2n+1, 2x}^{i}(\mathbf{A},\mathbf{B},\mathbf{C}))}{\M_{q}(H_{2n+1, 2x}^{i}(\mathbf{A},\mathbf{B},\mathbf{C}))}=\frac{\displaystyle\prod_{i=1}^{2n+1}\langle i\rangle_{q,2x}}{\Bigg[\displaystyle\prod_{i=1}^{n}\langle 2i\rangle_{q,2x}\Bigg]^{2}}\cdot\frac{\displaystyle\prod_{r\in R}\langle r\rangle_{q,2x}}{\displaystyle\prod_{l\in L}\langle l\rangle_{q,2x}}\cdot\frac{\displaystyle\prod_{r\in R_{v}}\langle r\rangle_{q,2x}^{+}}{\displaystyle\prod_{l\in L_{v}}\langle l\rangle_{q,2x}^{+}}.
\end{equation}

Our proof is organized as follows: we partition the set of lozenge tilings of the two regions $H_{2n+1, 2x}^{i}(\mathbf{A},\mathbf{B},\mathbf{C})$ and $\overline{H}_{2n+1, 2x}^{i}(\mathbf{A},\mathbf{B},\mathbf{C})$ according to lozenges that are bisected by the long diagonals of the boundary hexagons. Then, we show that the ratio between the tiling generating functions in the corresponding partition classes is a constant, which does not depend on the choice of partition classes.

For any lozenge tiling of $H_{2n+1, 2x}^{i}(\mathbf{A},\mathbf{B},\mathbf{C})$, let $W_1$ be the set of labels of the unit segments on $\ell_{1}$ that bisect lozenges in the tiling. Similarly, we set $W_2$, $W_3$, $W_4$, $W_5$, and $W_6$ to be the sets of labels of the unit segments on $\ell_{2}$, $\ell_{3}$, $\ell_{4}$, $\ell_{5}$, and $\ell_{6}$, respectively, that bisect lozenges in the tiling (see the left picture in Figure \ref{fcd}). For any tuples of sets $\mathbf{X}=(X_i)_{i\in I}$ and $\mathbf{Y}=(Y_i)_{i\in I}$, we define $\mathbf{X}\cup \mathbf{Y}\coloneqq(X_i\cup Y_i)_{i\in I}$. If we denote the multiset consisting of the elements of $W_2$ and $W_5$ by $\mathbf{W}_v$, then we have\footnote{The factor $\prod_{i\in \mathbf{W}_v}\frac{q^{2x+2i-1}+q^{-2x-2i+1}}{2}$ in \eqref{ecf} is the product of weights of all lozenges that are bisected by one of the three long diagonals. The reason why we only see the contribution of the two sets $W_{2}$ and $W_{5}$ is because $\ell_{2}$ and $\ell_{5}$ are part of the vertical long diagonal so that the lozenges bisected by them have weight other than $1$.}
\begin{equation}\label{ecf}
    \M_{q}(H_{2n+1, 2x}^{i}(\mathbf{A},\mathbf{B},\mathbf{C}))=\sum_{\mathbf{W}} \Bigg[ \M_{q}(H_{2n+1, 2x}^{i}(\mathbf{A}\cup\mathbf{W},\mathbf{B}\cup\mathbf{W},\mathbf{C})) \cdot \prod_{i\in \mathbf{W}_v}\frac{q^{2x+2i-1}+q^{-2x-2i+1}}{2}\Bigg]
\end{equation}
where $\mathbf{W}$ runs over all tuples $\mathbf{W}=(W_1,W_2,W_3,W_4,W_5,W_6)$ so that $W_i\cap(A_{i}\cup B_{i}\cup C_{i})=\varnothing$ for all $i$ and $\M_{q}(H_{2n+1, 2x}^{i}(\mathbf{A}\cup\mathbf{W},\mathbf{B}\cup\mathbf{W},\mathbf{C}))\neq 0$.
Since $\mathbf{W}$ represents labels of all lozenges that are bisected by long diagonals, the tiling generating function of $H_{2n+1, 2x}^{i}(\mathbf{A}\cup\mathbf{W},\mathbf{B}\cup\mathbf{W},\mathbf{C})$ is the product of the tiling generating functions of the seven subregions split by the three long diagonals, as indicated in the left picture in Figure \ref{fcd}. Note that these seven subregions are exactly the regions appearing in Lemmas \ref{tca} and \ref{tcb}.
Hence, we have\footnote{Here, we use the fact that the weight assignment on lozenges is symmetric with respect to the $j$-axis because $\frac{q^{i}+q^{-i}}{2}=\frac{q^{-i}+q^{i}}{2}$.}
\begin{equation}\label{ecg}
\begin{aligned}
    &\M_{q}(H_{2n+1, 2x}^{i}(\mathbf{A}\cup\mathbf{W},\mathbf{B}\cup\mathbf{W},\mathbf{C}))\\
    =&\M_{q}(Q_{n,0}(B_1\cup W_1-1))\cdot \M_{q,\nearrow}(T_{2n+1,2x}(A_1\cup W_1,B_2\cup W_2))\cdot \M_{q,\nearrow}(T_{2n+1,0}(B_3\cup W_3,A_2\cup W_2))\\
    &\cdot \M_{q,\uparrow}(T_{2n+1,2x}(B_4\cup W_4,A_3\cup W_3))\cdot \M_{q,\nearrow}(T_{2n+1,0}(A_4\cup W_4,B_5\cup W_5))\\
    &\cdot \M_{q,\nearrow}(T_{2n+1,2x}(B_6\cup W_6,A_5\cup W_5))\cdot \M_{q}(Q_{n,0}(A_6\cup W_6-1)).
\end{aligned}
\end{equation}

We can apply the same partitioning to the other region $\overline{H}_{2n+1, 2x}^{i}(\mathbf{A},\mathbf{B},\mathbf{C})$, then we get
\begin{equation}\label{ech}
    \M_{q}(\overline{H}_{2n+1, 2x}^{i}(\mathbf{A},\mathbf{B},\mathbf{C}))=\sum_{\mathbf{W}} \Bigg[ \M_{q}(\overline{H}_{2n+1, 2x}^{i}(\mathbf{A}\cup\mathbf{W},\mathbf{B}\cup\mathbf{W},\mathbf{C})) \cdot \prod_{i\in \mathbf{W}_v}\frac{q^{2x+2i-1}+q^{-2x-2i+1}}{2}\Bigg]
\end{equation}
where $\mathbf{W}$ runs over all tuples $\mathbf{W}=(W_1,W_2,W_3,W_4,W_5,W_6)$ so that $W_i\cap(A_{i}\cup B_{i}\cup C_{i})=\varnothing$ for all $i$ and $\M_{q}(\overline{H}_{2n+1, 2x}^{i}(\mathbf{A}\cup\mathbf{W},\mathbf{B}\cup\mathbf{W},\mathbf{C}))\neq 0$, and\footnote{We use a simple fact that the tiling generating function is unchanged if we remove forced lozenges weighted by $1$ from a region. For example, in the right picture in Figure \ref{fcd}, the tiling generating function is unchanged if we delete the forced lozenges marked in blue from the region, as they are always covered by lozenges in all possible lozenge tilings and they are weighted by $1$.}
\begin{equation}\label{eci}
\begin{aligned}
    &\M_{q}(\overline{H}_{2n+1, 2x}^{i}(\mathbf{A}\cup\mathbf{W},\mathbf{B}\cup\mathbf{W},\mathbf{C}))\\
    =&\M_{q}(Q_{n,x}(B_1\cup W_1-1))\cdot \M_{q,\nearrow}(T_{2n+1,0}(A_1\cup W_1,B_2\cup W_2))\cdot \M_{q,\nearrow}(T_{2n+1,2x}(B_3\cup W_3,A_2\cup W_2))\\
    &\cdot \M_{q,\uparrow}(T_{2n+1,0}(B_4\cup W_4,A_3\cup W_3))\cdot \M_{q,\nearrow}(T_{2n+1,2x}(A_4\cup W_4,B_5\cup W_5))\\
    &\cdot \M_{q,\nearrow}(T_{2n+1,0}(B_6\cup W_6,A_5\cup W_5))\cdot \M_{q}(Q_{n,x}(A_6\cup W_6-1)).
\end{aligned}
\end{equation}

\begin{figure}
    \centering
    \includegraphics[width=1\textwidth]{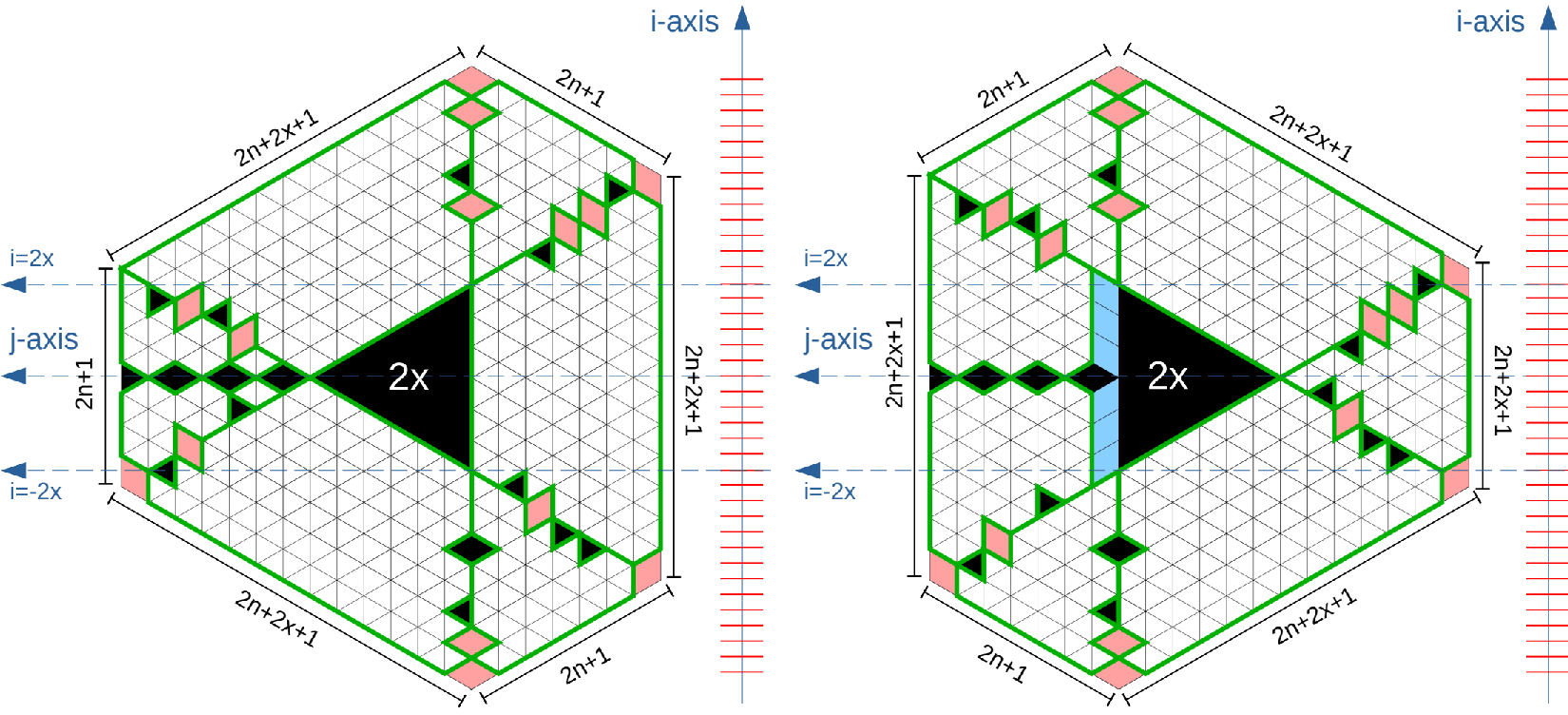}
    \caption{The pictures illustrate how the regions $H_{7, 6}^{i}(\mathbf{A}\cup\mathbf{W},\mathbf{B}\cup\mathbf{W},\mathbf{C})$ (left) and $\overline{H}_{7, 6}^{i}(\mathbf{A}\cup\mathbf{W},\mathbf{B}\cup\mathbf{W},\mathbf{C})$ (right) are split into seven subregions. In these pictures, $\mathbf{A}$, $\mathbf{B}$, and $\mathbf{C}$ are the same as in Figure \ref{fbb}, $W_1=\{3,5\}$, $W_2=\{3,6,7\}$, $W_3=\{4,5,7\}$, $W_4=\{3,7\}$, $W_5=\{6,7\}$, and $W_6=\{5,7\}$.}
    \label{fcd}
\end{figure}

Now, we verify that the sums in \eqref{ecf} and \eqref{ech} run over the same tuples $\mathbf{W}$. From Lemma \ref{tca}, Lemma \ref{tcb}, \eqref{ecg}, and \eqref{eci}, we can check the following equivalence:
\begin{equation}\label{ecj}
\begin{aligned}
    &\M_{q}(H_{2n+1, 2x}^{i}(\mathbf{A}\cup\mathbf{W},\mathbf{B}\cup\mathbf{W},\mathbf{C}))\neq 0\\
    &
    \begin{aligned}
        \iff \text{All seven terms on the right side of \eqref{ecg} are nonzero.}
    \end{aligned}
    \\
    &
    \begin{aligned}
        \iff \text{All seven terms on the right side of \eqref{eci} are nonzero.}
    \end{aligned}
    \\
    &\iff \M_{q}(\overline{H}_{2n+1, 2x}^{i}(\mathbf{A}\cup\mathbf{W},\mathbf{B}\cup\mathbf{W},\mathbf{C}))\neq 0.
\end{aligned}
\end{equation}

Thus, we confirm that the sums in \eqref{ecf} and \eqref{ech} run over the same tuples $\mathbf{W}$. Furthermore, for any such $\mathbf{W}$, by Lemma \ref{tca}, Lemma \ref{tcb}, \eqref{ecg}, and \eqref{eci}, we have
\begin{equation}\label{eck}
\begin{aligned}
    &\frac{\M_{q}(\overline{H}_{2n+1, 2x}^{i}(\mathbf{A}\cup\mathbf{W},\mathbf{B}\cup\mathbf{W},\mathbf{C}))}{\M_{q}(H_{2n+1, 2x}^{i}(\mathbf{A}\cup\mathbf{W},\mathbf{B}\cup\mathbf{W},\mathbf{C}))}\\
    =&\frac{\M_{q}(Q_{n,x}(B_1\cup W_1-1))}{\M_{q}(Q_{n,0}(B_1\cup W_1-1))}
        \cdot\frac{\M_{q,\nearrow}(T_{2n+1,0}(A_1\cup W_1,B_2\cup W_2))}{\M_{q,\nearrow}(T_{2n+1,2x}(A_1\cup W_1,B_2\cup W_2))}
        \cdot\frac{\M_{q,\nearrow}(T_{2n+1,2x}(B_3\cup W_3,A_2\cup W_2))}{\M_{q,\nearrow}(T_{2n+1,0}(B_3\cup W_3,A_2\cup W_2))}\\
        &\cdot\frac{\M_{q,\uparrow}(T_{2n+1,0}(B_4\cup W_4,A_3\cup W_3))}{\M_{q,\uparrow}(T_{2n+1,2x}(B_4\cup W_4,A_3\cup W_3))}
        \cdot\frac{\M_{q,\nearrow}(T_{2n+1,2x}(A_4\cup W_4,B_5\cup W_5))}{\M_{q,\nearrow}(T_{2n+1,0}(A_4\cup W_4,B_5\cup W_5))}\\
        &\cdot\frac{\M_{q,\nearrow}(T_{2n+1,0}(B_6\cup W_6,A_5\cup W_5))}{\M_{q,\nearrow}(T_{2n+1,2x}(B_6\cup W_6,A_5\cup W_5))}\cdot\frac{\M_{q}(Q_{n,x}(A_6\cup W_6-1))}{\M_{q}(Q_{n,0}(A_6\cup W_6-1))}\\
        =&\frac{\displaystyle\prod_{b\in B_1\cup W_1}\langle b\rangle_{q,2x}}{\displaystyle\prod_{i=1}^{n}\langle 2i\rangle_{q,2x}}
        \cdot\frac{\displaystyle\prod_{i=1}^{2n+1}\langle i\rangle_{q,2x}}{\displaystyle\prod_{a\in A_1\cup W_1}\langle a\rangle_{q,2x}\prod_{b\in B_2\cup W_2}\Big[\langle b\rangle_{q,2x}\langle b\rangle_{q,2x}^{+}\Big]}\cdot\frac{\displaystyle\prod_{b\in B_3\cup W_3}\langle b\rangle_{q,2x}\prod_{a\in A_2\cup W_2}\Big[\langle a\rangle_{q,2x}\langle a\rangle_{q,2x}^{+}\Big]}{\displaystyle\prod_{i=1}^{2n+1}\langle i\rangle_{q,2x}}\\
        &\cdot\frac{\displaystyle\prod_{i=1}^{2n+1}\langle i\rangle_{q,2x}}{\displaystyle\prod_{b\in B_4\cup W_4}\langle b\rangle_{q,2x}\prod_{a\in A_3\cup W_3}\langle a\rangle_{q,2x}}\cdot\frac{\displaystyle\prod_{a\in A_4\cup W_4}\langle a\rangle_{q,2x}\prod_{b\in B_5\cup W_5}\Big[\langle b\rangle_{q,2x}\langle b\rangle_{q,2x}^{+}\Big]}{\displaystyle\prod_{i=1}^{2n+1}\langle i\rangle_{q,2x}}\\
        &\cdot\frac{\displaystyle\prod_{i=1}^{2n+1}\langle i\rangle_{q,2x}}{\displaystyle\prod_{b\in B_6\cup W_6}\langle b\rangle_{q,2x}\prod_{a\in A_5\cup W_5}\Big[\langle a\rangle_{q,2x}\langle a\rangle_{q,2x}^{+}\Big]}
        \cdot\frac{\displaystyle\prod_{a\in A_6\cup W_6}\langle a\rangle_{q,2x}}{\displaystyle\prod_{i=1}^{n}\langle 2i\rangle_{q,2x}}.
\end{aligned}
\end{equation}

After the cancellation, we get the following simple expression.
\begin{equation}\label{ecl}
\begin{aligned}
    &\frac{\displaystyle\prod_{i=1}^{2n+1}\langle i\rangle_{q,2x}}{\Bigg[\displaystyle\prod_{i=1}^{n}\langle 2i\rangle_{q,2x}\Bigg]^2}
    \cdot\frac{\displaystyle\prod_{a\in A_2}\langle a\rangle_{q,2x}\prod_{a\in A_4}\langle a\rangle_{q,2x}\prod_{a\in A_6}\langle a\rangle_{q,2x}}{{\displaystyle\prod_{a\in A_1}\langle a\rangle_{q,2x}\prod_{a\in A_3}\langle a\rangle_{q,2x}\prod_{a\in A_5}\langle a\rangle_{q,2x}}}\\
    &\cdot\frac{\displaystyle\prod_{b\in B_1}\langle b\rangle_{q,2x}\prod_{b\in B_3}\langle b\rangle_{q,2x}\prod_{b\in B_5}\langle b\rangle_{q,2x}}{\displaystyle\prod_{b\in B_2}\langle b\rangle_{q,2x}\prod_{b\in B_4}\langle b\rangle_{q,2x}\prod_{b\in B_6}\langle b\rangle_{q,2x}}\cdot\frac{\displaystyle\prod_{a\in A_2}\langle a\rangle_{q,2x}^{+}\prod_{b\in B_5}\langle b\rangle_{q,2x}^{+}}{\displaystyle\prod_{b\in B_2}\langle b\rangle_{q,2x}^{+}\prod_{a\in A_5}\langle a\rangle_{q,2x}^{+}}\\
    =&\frac{\displaystyle\prod_{i=1}^{2n+1}\langle i\rangle_{q,2x}}{\Bigg[\displaystyle\prod_{i=1}^{n}\langle 2i\rangle_{q,2x}\Bigg]^{2}}\cdot\frac{\displaystyle\prod_{r\in R}\langle r\rangle_{q,2x}}{\displaystyle\prod_{l\in L}\langle l\rangle_{q,2x}}\cdot\frac{\displaystyle\prod_{r\in R_{v}}\langle r\rangle_{q,2x}^{+}}{\displaystyle\prod_{l\in L_{v}}\langle l\rangle_{q,2x}^{+}}.
\end{aligned}
\end{equation}

Since this expression does not depend on $\mathbf{W}$, combining it with \eqref{ecf}, \eqref{ech}, and \eqref{eck}, we get
\begin{equation}\label{ecm}
    \frac{\M_{q}(\overline{H}_{2n+1, 2x}^{i}(\mathbf{A},\mathbf{B},\mathbf{C}))}{\M_{q}(H_{2n+1, 2x}^{i}(\mathbf{A},\mathbf{B},\mathbf{C}))}=\frac{\displaystyle\prod_{i=1}^{2n+1}\langle i\rangle_{q,2x}}{\Bigg[\displaystyle\prod_{i=1}^{n}\langle 2i\rangle_{q,2x}\Bigg]^{2}}\cdot\frac{\displaystyle\prod_{r\in R}\langle r\rangle_{q,2x}}{\displaystyle\prod_{l\in L}\langle l\rangle_{q,2x}}\cdot\frac{\displaystyle\prod_{r\in R_{v}}\langle r\rangle_{q,2x}^{+}}{\displaystyle\prod_{l\in L_{v}}\langle l\rangle_{q,2x}^{+}}.
\end{equation}
This completes the proof of \eqref{ebb}.

We now prove Theorem \ref{tba} when $n$ is even. In this case, we need to show the following:
\begin{equation}\label{ebc}
    \frac{\M_{q}(\overline{H}_{2n, 2x}^{i}(\mathbf{A},\mathbf{B},\mathbf{C}))}{\M_{q}(H_{2n, 2x}^{i}(\mathbf{A},\mathbf{B},\mathbf{C}))}=\frac{\displaystyle\prod_{i=1}^{2n}\langle i\rangle_{q,2x}}{\Bigg[\displaystyle\prod_{i=1}^{n}\langle 2i\rangle_{q,2x}\Bigg]^{2}}\cdot\frac{\displaystyle\prod_{r\in R}\langle r\rangle_{q,2x}}{\displaystyle\prod_{l\in L}\langle l\rangle_{q,2x}}\cdot\frac{\displaystyle\prod_{r\in R_{v}}\langle r\rangle_{q,2x}^{+}}{\displaystyle\prod_{l\in L_{v}}\langle l\rangle_{q,2x}^{+}}.
\end{equation}

We first observe that the region $H_{2n, 2x}^{i}(\mathbf{A},\mathbf{B},\mathbf{C})$ has the same number of lozenge tilings as the region $H_{2n+1, 2x}^{i}(\mathbf{A}',\mathbf{B}',\mathbf{C}')$, where $\mathbf{A}'=(A_{1}',\ldots,A_{6}')$, $\mathbf{B}'=(B_{1}',\ldots,B_{6}')$, and $\mathbf{C}'=(C_{1}',\ldots,C_{6}')$ are
    \begin{itemize}
        \item $A_{i}'=A_{i}\cup\{2n+1\}$ for $i=1,2,3$ and $A_{i}'=A_{i}$ for $i=4,5,6$,
        \item $B_{i}'=B_{i}\cup\{2n+1\}$ for $i=5,6$ and $B_{i}'=B_{i}$ for $i=1,2,3,4$, and
        \item $C_{4}'=C_{4}\cup\{2n+1\}$ and $C_{i}'=C_{i}$ for $i=1,2,3,5,6$.
    \end{itemize}    
    This is because, after removing forced lozenges from $H_{2n+1, 2x}^{i}(\mathbf{A}',\mathbf{B}',\mathbf{C}')$, one obtains the region $H_{2n, 2x}^{i}(\mathbf{A},\mathbf{B},\mathbf{C})$ (compare the two regions in Figure \ref{fce}). However, their tiling generating functions are different, as some of the forced lozenges have a weight different from $1$. More precisely, the forced lozenges along the northwestern (and also southwestern) boundary of the boundary hexagon have weights $\langle2n+2x+1\rangle_{q}^{+},\ldots,\langle4n+2x\rangle_{q}^{+}$. Thus, the tiling generating functions of these two regions have the following simple relation.
    \begin{equation}\label{ecn}
        \M_{q}(H_{2n, 2x}^{i}(\mathbf{A},\mathbf{B},\mathbf{C}))=\frac{\M_{q}(H_{2n+1, 2x}^{i}(\mathbf{A}',\mathbf{B}',\mathbf{C}'))}{\big[\langle 2n+2x+1\rangle_{q,2n}^{+}\big]^2}.
    \end{equation}

\begin{figure}
    \centering
    \includegraphics[width=1\textwidth]{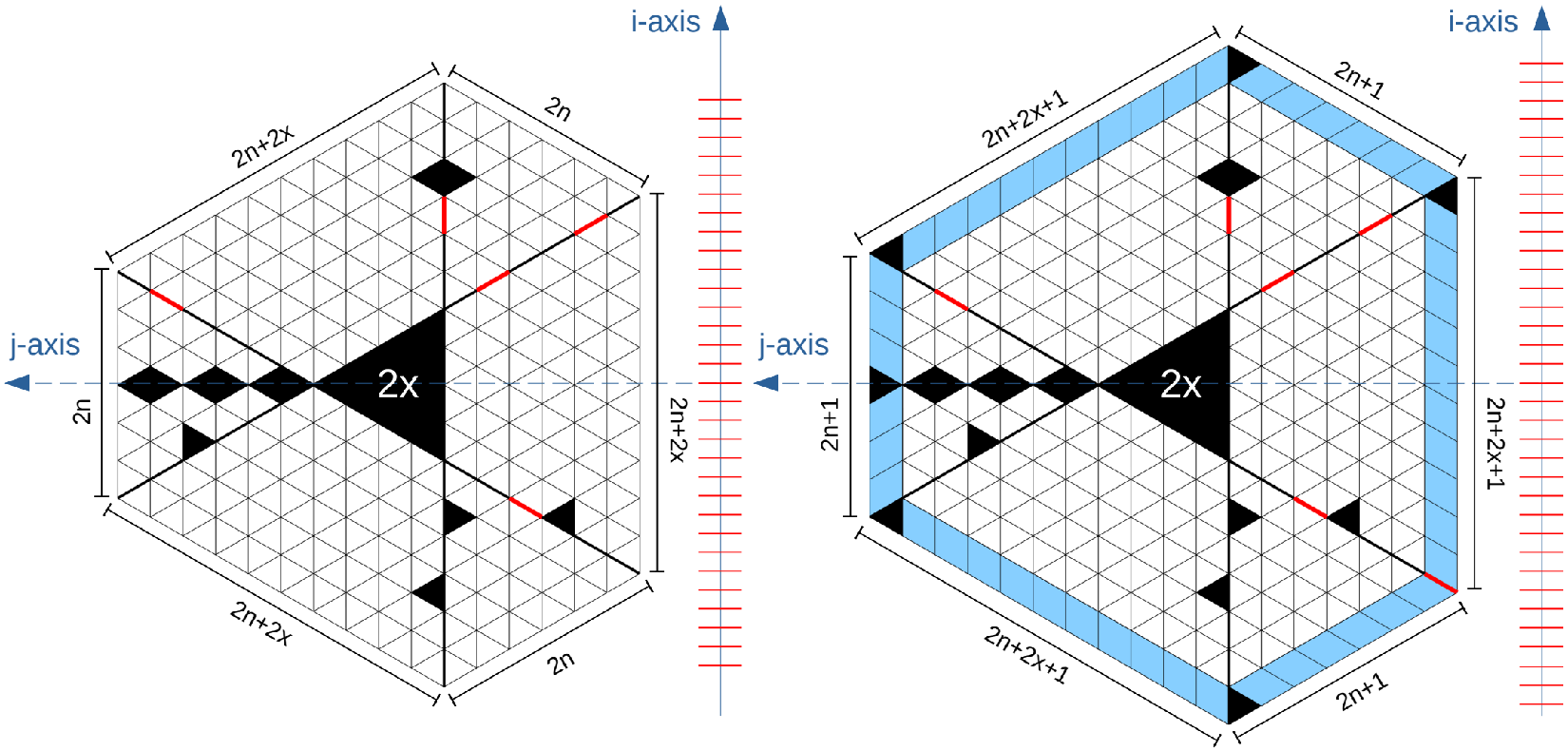}
    \caption{$H_{6,4}^{i}(\mathbf{A},\mathbf{B},\mathbf{C})$ (left) and $H_{7,4}^{i}(\mathbf{A}',\mathbf{B}',\mathbf{C}')$ (right), where $\mathbf{A},\mathbf{B}$, and $\mathbf{C}$ are the same as in Figure \ref{fbc} and $\mathbf{A}',\mathbf{B}'$, and $\mathbf{C}'$ are as explained in the proof. One can check that the region on the right has $5$ more unit triangles removed and also has one more barrier than the left region.}
    \label{fce}
\end{figure}

\begin{figure}
    \centering
    \includegraphics[width=1\textwidth]{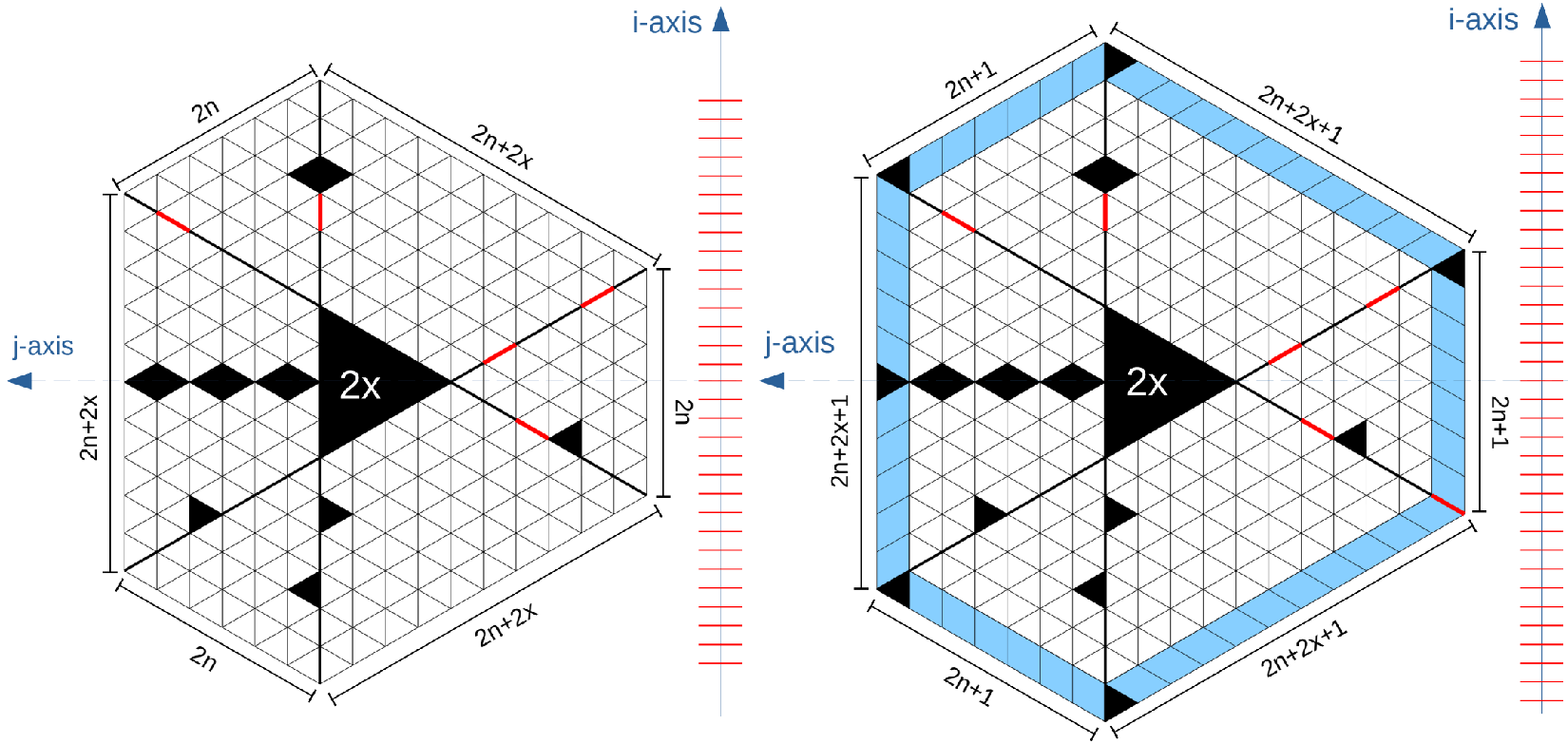}
    \caption{$\overline{H}_{6,4}^{i}(\mathbf{A},\mathbf{B},\mathbf{C})$ (left) and $\overline{H}_{7,4}^{i}(\mathbf{A}',\mathbf{B}',\mathbf{C}')$ (right), where $\mathbf{A},\mathbf{B}$, and $\mathbf{C}$ (as well as $\mathbf{A}',\mathbf{B}'$, and $\mathbf{C}'$) are the same as in Figure \ref{fce}.}
    \label{fcf}
\end{figure}
    
    Note that their counterpart regions, $\overline{H}_{2n, 2x}^{i}(\mathbf{A},\mathbf{B},\mathbf{C})$ and $\overline{H}_{2n+1, 2x}^{i}(\mathbf{A}',\mathbf{B}',\mathbf{C}')$, have a similar relation: they have the same number of lozenge tilings (compare the two regions in Figure \ref{fcf}), but their tiling generating functions differ by a product of weights of forced lozenges in $\overline{H}_{2n+1, 2x}^{i}(\mathbf{A}',\mathbf{B}',\mathbf{C}')$. From this observation, we have
    \begin{equation}\label{eco}
        \M_{q}(\overline{H}_{2n, 2x}^{i}(\mathbf{A},\mathbf{B},\mathbf{C}))=\frac{\M_{q}(\overline{H}_{2n+1, 2x}^{i}(\mathbf{A}',\mathbf{B}',\mathbf{C}'))}{\big[\langle 2n+1\rangle_{q,2n+2x}^{+}\big]^2}.
    \end{equation}

    Using \eqref{ebb}, we know that the ratio of the tiling generating functions of $H_{2n+1, 2x}^{i}(\mathbf{A}',\mathbf{B}',\mathbf{C}')$ and $\overline{H}_{2n+1, 2x}^{i}(\mathbf{A}',\mathbf{B}',\mathbf{C}')$ is given by the following simple product formula:
    \begin{equation}\label{ecp}
        \frac{\M_{q}(\overline{H}_{2n+1, 2x}^{i}(\mathbf{A}',\mathbf{B}',\mathbf{C}'))}{\M_{q}(H_{2n+1, 2x}^{i}(\mathbf{A}',\mathbf{B}',\mathbf{C}'))}=\frac{\displaystyle\prod_{i=1}^{2n+1}\langle i\rangle_{q,2x}}{\Bigg[\displaystyle\prod_{i=1}^{n}\langle 2i\rangle_{q,2x}\Bigg]^{2}}\cdot\frac{\displaystyle\prod_{r\in R'}\langle r\rangle_{q,2x}}{\displaystyle\prod_{l\in L'}\langle l\rangle_{q,2x}}\cdot\frac{\displaystyle\prod_{r\in R_{v}'}\langle r\rangle_{q,2x}^{+}}{\displaystyle\prod_{l\in L_{v}'}\langle l\rangle_{q,2x}^{+}},
    \end{equation}
    where 
    \begin{itemize}
        \item $R'$ is a multiset that consists of elements of the six sets $A_2', A_4', A_6', B_1', B_3', \text{ and } B_5'$,
        \item $L'$ is a multiset that consists of elements of the six sets $A_1', A_3', A_5', B_2', B_4', \text{ and } B_6'$,
        \item $R_{v}'$ is a multiset that consists of elements of the two sets $A_2'$ and $B_5'$,
        \item $L_{v}'$ is a multiset that consists of elements of the two sets $B_2'$ and $A_5'$.
    \end{itemize}
    Observe that
    \begin{itemize}
        \item the multiset $R'$ has two more elements, $2n+1$ and $2n+1$, than the multiset $R$,
        \item the multiset $L'$ has three more elements, $2n+1$, $2n+1$, and $2n+1$, than the multiset $L$,
        \item the multiset $R_{v}'$ has two more elements, $2n+1$ and $2n+1$, than the multiset $R_{v}$, and
        \item the multiset $L_{v}'$ is the same as the multiset $L_{v}$.
    \end{itemize}
    From this observation, we have
    \begin{equation}\label{ecq}
        \frac{\displaystyle\prod_{r\in R'}\langle r\rangle_{q,2x}}{\displaystyle\prod_{l\in L'}\langle l\rangle_{q,2x}}\cdot\frac{\displaystyle\prod_{r\in R_{v}'}\langle r\rangle_{q,2x}^{+}}{\displaystyle\prod_{l\in L_{v}'}\langle l\rangle_{q,2x}^{+}}=\frac{\Big[\langle 2n+1\rangle_{q,2x}^{+}\Big]^2}{\langle 2n+1\rangle_{q,2x}}\cdot\frac{\displaystyle\prod_{r\in R}\langle r\rangle_{q,2x}}{\displaystyle\prod_{l\in L}\langle l\rangle_{q,2x}}\cdot\frac{\displaystyle\prod_{r\in R_{v}}\langle r\rangle_{q,2x}^{+}}{\displaystyle\prod_{l\in L_{v}}\langle l\rangle_{q,2x}^{+}}.
    \end{equation}
  
    Combining \eqref{ecn}--\eqref{ecq} and using the identity $\langle 2n+1\rangle_{q,2n+2x}^{+}=\langle 2n+1\rangle_{q,2x}^{+}\cdot\langle 2n+2x+1\rangle_{q,2n}^{+}$, we obtain
    \begin{equation}\label{ecr}
        \frac{\M_{q}(\overline{H}_{2n, 2x}^{i}(\mathbf{A},\mathbf{B},\mathbf{C}))}{\M_{q}(H_{2n, 2x}^{i}(\mathbf{A},\mathbf{B},\mathbf{C}))}=\frac{\displaystyle\prod_{i=1}^{2n}\langle i\rangle_{q,2x}}{\Bigg[\displaystyle\prod_{i=1}^{n}\langle 2i\rangle_{q,2x}\Bigg]^{2}}\cdot\frac{\displaystyle\prod_{r\in R}\langle r\rangle_{q,2x}}{\displaystyle\prod_{l\in L}\langle l\rangle_{q,2x}}\cdot\frac{\displaystyle\prod_{r\in R_{v}}\langle r\rangle_{q,2x}^{+}}{\displaystyle\prod_{l\in L_{v}}\langle l\rangle_{q,2x}^{+}}.
    \end{equation}
    This completes the proof of \eqref{ebc}. Combining \eqref{ebb} and \eqref{ebc}, we prove Theorem \ref{tba}.
\end{proof}


\section{Application: Hexagonal regions with intrusions and shamrocks removed}\label{sec:4}

In this section, we give a combinatorial explanation of the observation that we made in the introduction: the number (more generally, the tiling generating function) of lozenge tilings of a hexagonal region with an intrusion and a symmetric shamrock removed, as mentioned in the introduction, is given by a simple product formula. In fact, we will show that the same is true, regardless of the size and orientation of the symmetric shamrocks. Before we continue, we recall some recent progress in research in this direction, as our enumeration results rely on some of the previous results.

To generalize MacMahon's results on the number of lozenge tilings of hexagonal regions (introduced in Section \ref{sec:1}. See the first paragraph), researchers came up with various shapes of regions and deleted them from hexagonal regions, with the hope that the numbers of lozenge tilings of the resulting regions are given by simple product formulas.

\begin{figure}
    \centering
    \includegraphics[width=0.5\textwidth]{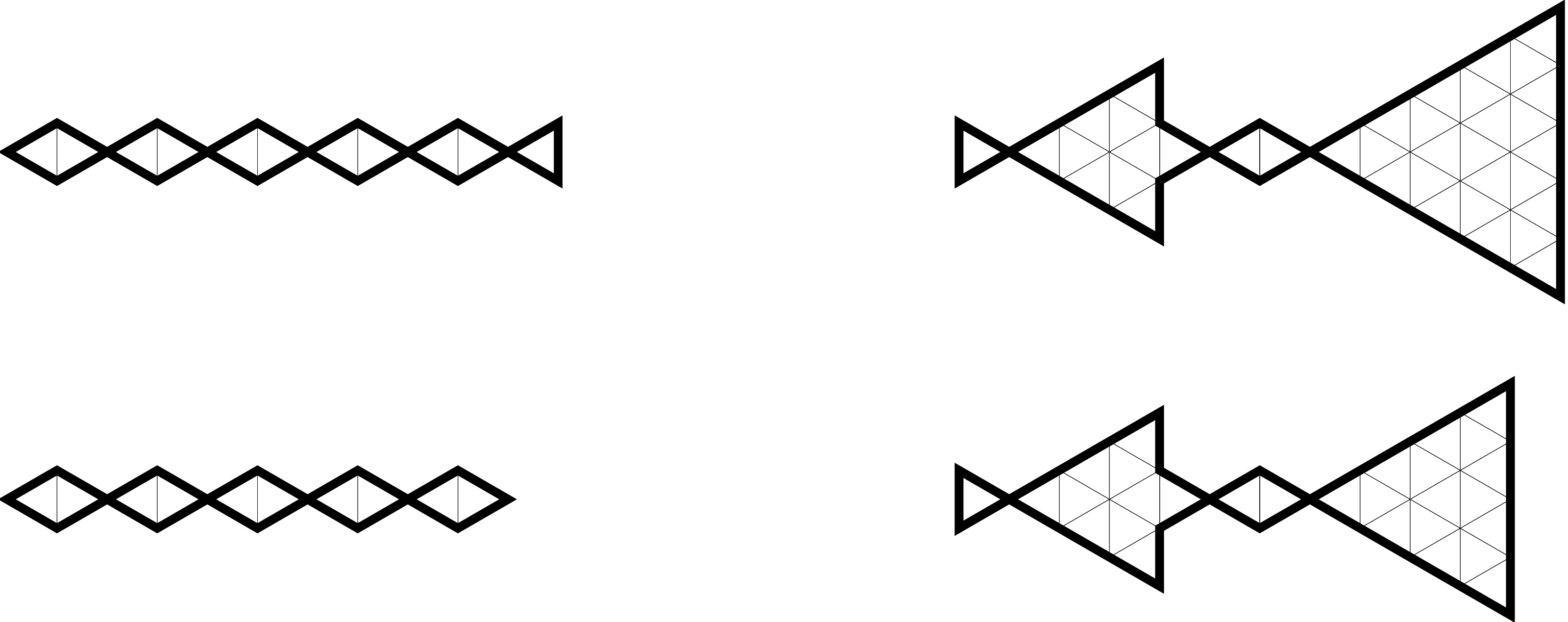}
    \caption{An intrusion of length $11$ (top left), an intrusion of length $10$ (bottom left), and two generalized intrusions (top right and bottom right).}
    \label{fda}
\end{figure}

\begin{figure}
    \centering
    \includegraphics[width=0.8\textwidth]{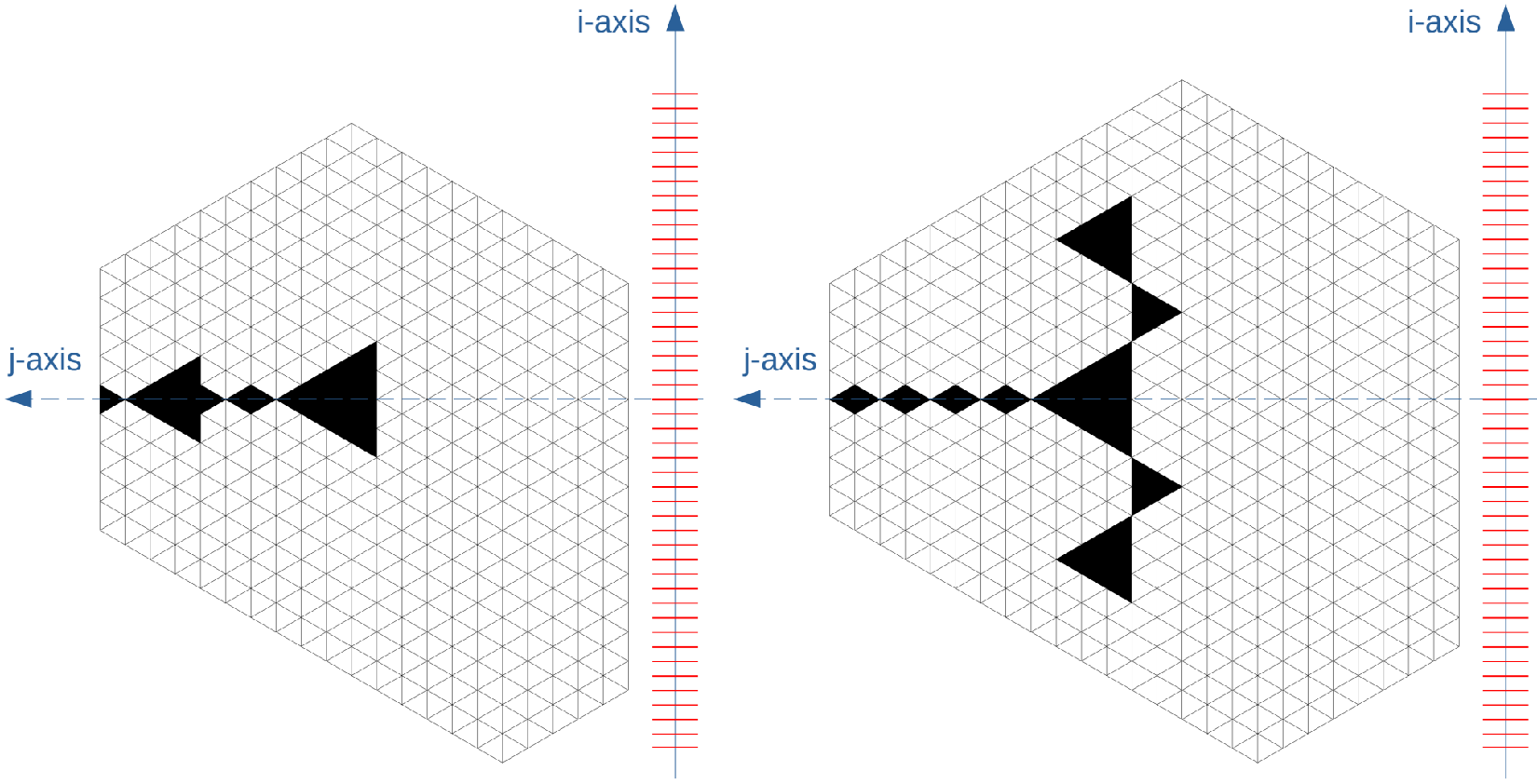}
    \caption{A hexagon with a generalized intrusion removed (left) and a hexagon with an intrusion and a symmetric fern removed (right). The regions are placed on the $(i,j)$-coordinate plane so that the $j$-axis cuts through the intrusions.}
    \label{fdb}
\end{figure}

\textit{An intrusion} is a collection of unit triangles along a horizontal line that are adjacent to each other (see the two pictures on the left in Figure \ref{fda}). In \cite{B2}, the first author showed that if we delete an intrusion from a hexagon so that the intrusion is on the perpendicular bisector of the left side and is adjacent to the left side, then the number of lozenge tilings of the resulting region is always given by a simple product formula (recall the left picture in Figure \ref{faa}). Note that an intrusion consists of left-pointing unit triangles and right-pointing unit triangles. If we delete the leftmost left-pointing unit triangle and allow the sizes of the other left-pointing triangles to be arbitrary odd integers (while all right-pointing triangles must be unit triangles), except the rightmost left-pointing one, which can have an arbitrary size, the resulting shape is called \textit{a generalized intrusion} (see the two pictures on the right in Figure \ref{fda}). In \cite{BL1}, the authors deleted a generalized intrusion from a hexagon so that it touched the left side of the hexagon and the perpendicular bisector of the left side cut through the generalized intrusion. Then the authors put the region on the $(i,j)$-plane so that the perpendicular bisector of the left side is the $j$-axis and weight the unit lozenges in the regions exactly the same way as we did in Section \ref{sec:2} (see the left picture in Figure \ref{fdb}). The authors showed that the tiling generating function of the resulting region is given by a simple product formula in \cite{BL1}.

\begin{figure}
    \centering
    \includegraphics[width=0.5\textwidth]{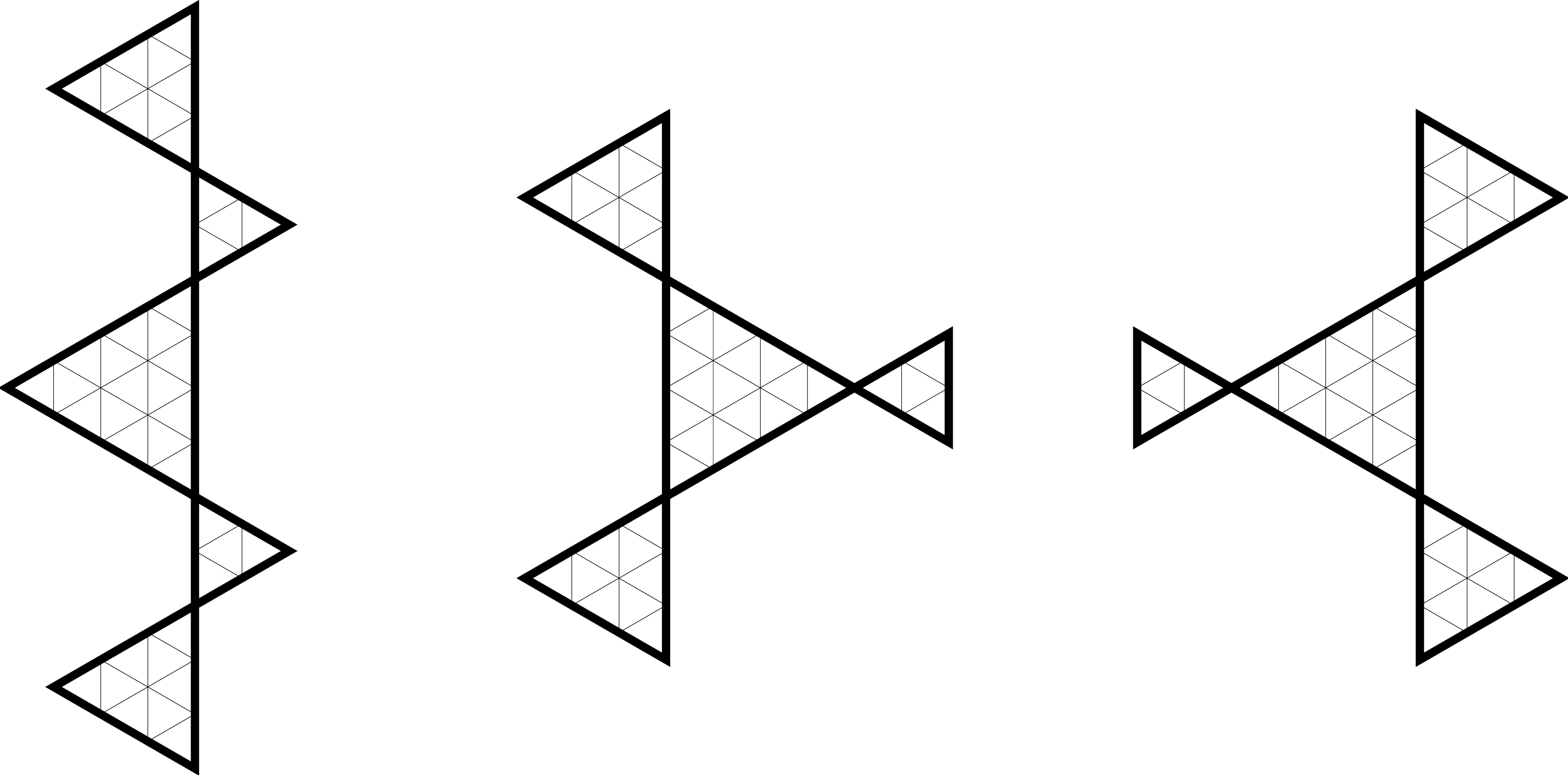}
    \caption{A symmetric fern consisting of triangles of size $3$, $2$, $4$, $2$, and $3$ from top to bottom (left), a symmetric shamrock $S(4,3,3,2)$ (middle), and a flipped symmetric shamrock $\overline{S}(4,3,3,2)$ (right).}
    \label{fdc}
\end{figure}

\textit{A fern} is a string of triangles of arbitrary sizes that alternate orientations, touch at corners, and are lined up along an axis. In \cite{ciucu2017other}, Ciucu showed that if a fern is deleted from the center of a hexagon, then the number of lozenge tilings of the resulting region is given by a simple product formula. A fern is \textit{symmetric} if it is invariant under reflection across a horizontal line (see the left picture in Figure \ref{fdc}), and the central triangle in the symmetric fern is called \textit{a core}. We assume that the core of a symmetric fern is left-pointing. In \cite{BL2}, the authors deleted an intrusion and a symmetric fern from a hexagon so that the intrusion touches both the midpoint of the left side and the core of the symmetric fern\footnote{We also assume that the symmetric fern is symmetric about the perpendicular bisector of the left side of the hexagon.}. Then the authors put the region on the $(i,j)$-plane so that the perpendicular bisector of the left side is the $j$-axis and the weight assignment on lozenges is exactly the same as we did in Section \ref{sec:2} (see the right picture in Figure \ref{fdb}). The authors showed that the tiling generating function of the resulting region is given by a simple product formula in \cite{BL2}. 

We now give a precise definition of a shamrock (it was informally defined in Section \ref{sec:1}). For nonnegative integers $a,b_1,b_2,$ and $c$, we first draw a right-pointing triangle of size $a$ on a triangular grid. This triangle (of size $a$) is \textit{a core} of a shamrock. From the core, we attach left-pointing triangles of sizes $b_1$, $b_2$, and $c$ so that they touch the top vertex, the bottom vertex, and the right vertex of the core, respectively. The resulting region is called \textit{a shamrock} whose core has size $a$ together with three lobes of size $b_1$, $b_2$, and $c$ (counterclockwise from the top) and is denoted by $S(a,b_1,b_2,c)$. If $b_1=b_2$, then the shamrock $S(a,b,b,c)$ becomes symmetric, so we call it \textit{a symmetric shamrock} (see the middle picture in Figure \ref{fdc}). The mirror image of the symmetric shamrock $S(a,b,b,c)$ about a vertical line is called \textit{a flipped symmetric shamrock} and is denoted by $\overline{S}(a,b,b,c)$ (see the right picture in Figure \ref{fdc}). Note that if $b_1=b_2=b$ and $c=0$, then $\overline{S}(a,b,b,0)$ becomes a symmetric fern that consists of three triangles of size $b$, $a$, and $b$ from top to bottom. The shamrock was first considered by Ciucu and Krattenthaler in \cite{CK2013dual}. There, they showed that if one deleted a shamrock from the center of a hexagon, then the number of lozenge tilings of the resulting region is given by a simple product formula. 

In this section, our goal is to show that if we delete an intrusion and a symmetric shamrock from a hexagon and put the resulting region on the $(i,j)$-coordinate plane appropriately, then the tiling generating function of the resulting region is given by a simple product formula. This is achieved using Theorem \ref{tba} and the authors' previous results \cite{BL1, BL2}. Since there are so many cases (depending on the size of parameters), instead of presenting formulas for every case, we present our results as follows:
\begin{itemize}
    \item We first present the results for some special cases where we can easily obtain explicit formulas.
    \item Then, we explain how the formulas for the general cases can be obtained.
\end{itemize}

We now consider four special cases. More precisely, we delete
\begin{enumerate}
    \item an intrusion and a shamrock $S(2a,b,b,c)$,
    \item an intrusion and a shamrock $S(2a+1,b,b,c)$,
    \item an intrusion and a flipped shamrock $\overline{S}(2a,b,b,2c)$ (or $\overline{S}(2a,b,b,2c+1)$), and
    \item an intrusion and a flipped shamrock $\overline{S}(2a+1,b,b,2c)$ (or $\overline{S}(2a+1,b,b,2c+1)$)
\end{enumerate}
from symmetric hexagons and show that their tiling generating functions are given by simple product formulas. The purpose of presenting the results for these special cases is not simply to show explicit formulas to the readers. Rather, it is to show readers how Theorem \ref{tba} can be applied to different shapes of shamrocks so that readers have clear ideas about how Theorem \ref{tba} can be applied to general situations.

\subsection{Case 1: Delete an intrusion and a symmetric shamrock \texorpdfstring{$S(2a,b,b,c)$}{with an even core}}\label{subsec:4.1}

\begin{figure}
    \centering
    \includegraphics[width=1\textwidth]{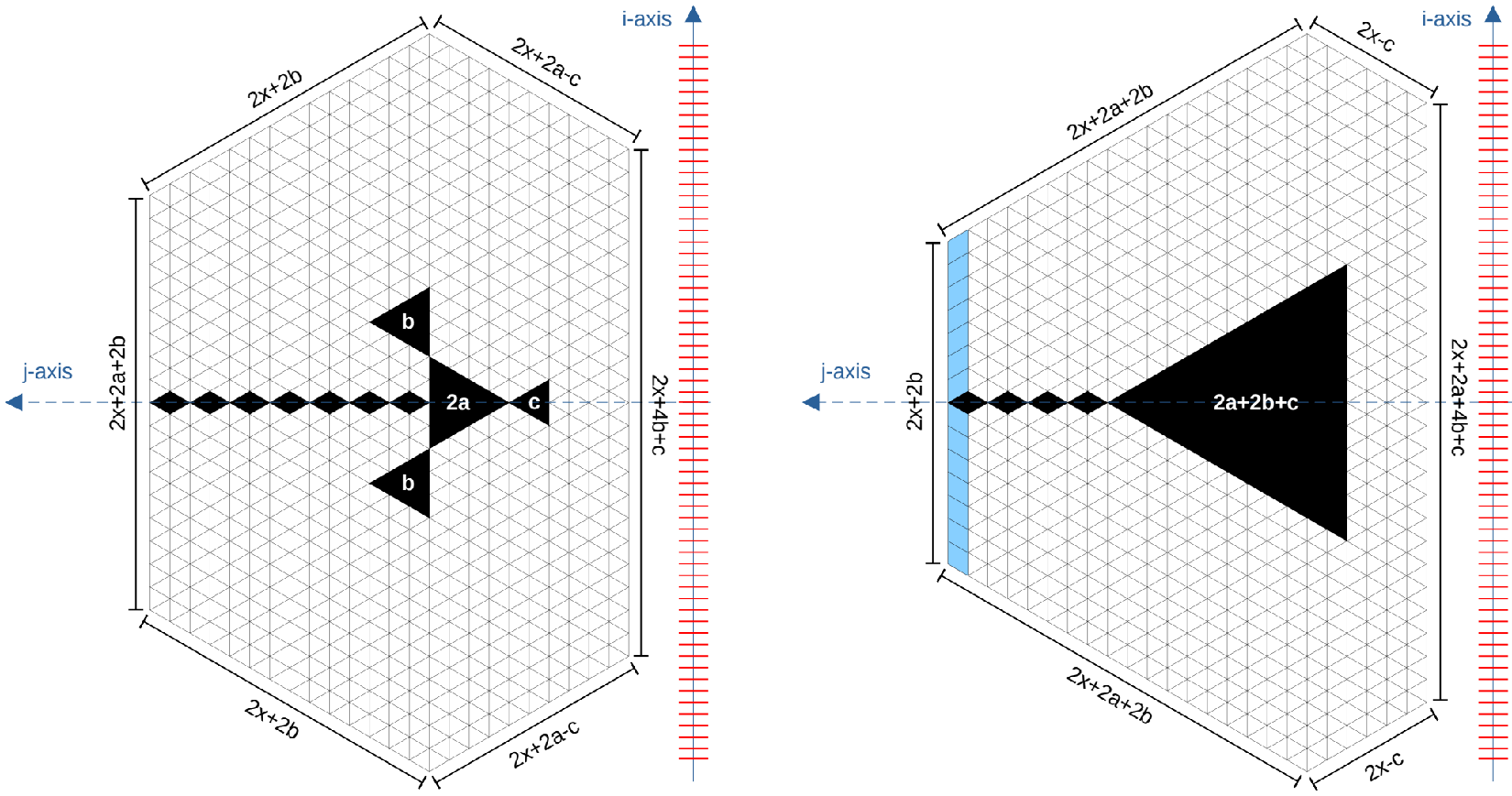}
    \caption{$P_{1}(a,b,c;x)$ (left) and $Q_{1}(a,b,c;x)$ (right). Here, $a=2$, $b=3$, $c=2$, and $x=4$.}
    \label{fdd}
\end{figure}

For nonnegative integers $a$, $b$, $c$, and $x$ such that $x\geq c$, consider a hexagon with sides of length $2x+2a+2b$, $2x+2b$, $2x+2a-c$, $2x+4b+c$, $2x+2a-c$, and $2x+2b$ clockwise from the left. From this region, consider a perpendicular bisector of the left side and make an intrusion of length $2x+2b$ on it. We also delete a symmetric shamrock $S(2a,b,b,c)$ from the region so that the rightmost vertex of the intrusion touches the midpoint of the left side of the core of the shamrock. We denote the resulting region by $P_{1}(a,b,c;x)$ (see the left picture in Figure \ref{fdd}). To define the counterpart region, we draw a hexagon of side length $2x+2b$, $2x+2a+2b$, $2x-c$, $2x+2a+4b+c$, $2x-c$, and $2x+2a+2b$ clockwise from the left. From this region, we make an intrusion of length $2x$ on the perpendicular bisector of the left side of the hexagon and also delete a left-pointing triangle of side length $2a+2b+c$ so that its left vertex touches the rightmost vertex of the intrusion. We denote the resulting region by $Q_{1}(a,b,c;x)$ (see the right picture in Figure \ref{fdd}). We place both regions $P_{1}(a,b,c;x)$ and $Q_{1}(a,b,c;x)$ on the $(i,j)$-coordinate plane so that the perpendicular bisectors of their left sides are $j$-axes. We further assume that all lozenges are weighted as introduced at the beginning of Section \ref{sec:2}. We claim that the ratio of the tiling generating functions of these two regions is given by a simple product formula.
\begin{thm}\label{tda}
    For nonnegative integers $a$, $b$, $c$, and $x$ such that $x\geq c$,
    \begin{equation}\label{eda}
        \frac{\M_{q}(P_{1}(a,b,c;x))}{\M_{q}(Q_{1}(a,b,c;x))}=\frac{\displaystyle\prod_{i=1}^{2x+2b}\langle i\rangle_{q,2a}\Bigg[\displaystyle\prod_{i=1}^{b-1}(\langle i \rangle_{q}^{+})^{b-i}\Bigg]^{2}}{\Bigg[\displaystyle\prod_{i=1}^{x+b}\langle 2i\rangle_{q,2a}\Bigg]^{2}}\cdot\frac{\displaystyle\prod_{r\in R_{1}}\langle r\rangle_{q,2a}}{\displaystyle\prod_{l\in L_{1}}\langle l\rangle_{q,2a}},
    \end{equation}
    where $R_{1}=[2x+2b]\setminus[2x-c]$ and $L_{1}$ is a multiset that consists of elements of the three sets $[b]$, $[b]$, and $[c]$.
\end{thm}

Note that the left-most strip in the region $Q_{1}(a,b,c;x)$ is uniquely tiled by lozenges that have weight $1$ (see the shaded lozenges in the right picture in Figure \ref{fdd}). Thus, if we remove the leftmost strip from this region, the new region has the same tiling generating function as $Q_{1}(a,b,c;x)$. Since this new region is a hexagon with a generalized intrusion removed (compare the right picture in Figure \ref{fdd} with the one on the left in Figure \ref{fdb}), we know that its tiling generating function is given by a simple product formula, as shown in \cite{BL1}. Thus, we can conclude that the tiling generating function of $Q_{1}(a,b,c;x)$ is also given by a simple product formula. Therefore, combining it with Theorem \ref{tda}, we conclude that the tiling generating function of $P_{1}(a,b,c;x)$ is also given by an explicit simple product formula.

\begin{figure}
    \centering
    \includegraphics[width=1\textwidth]{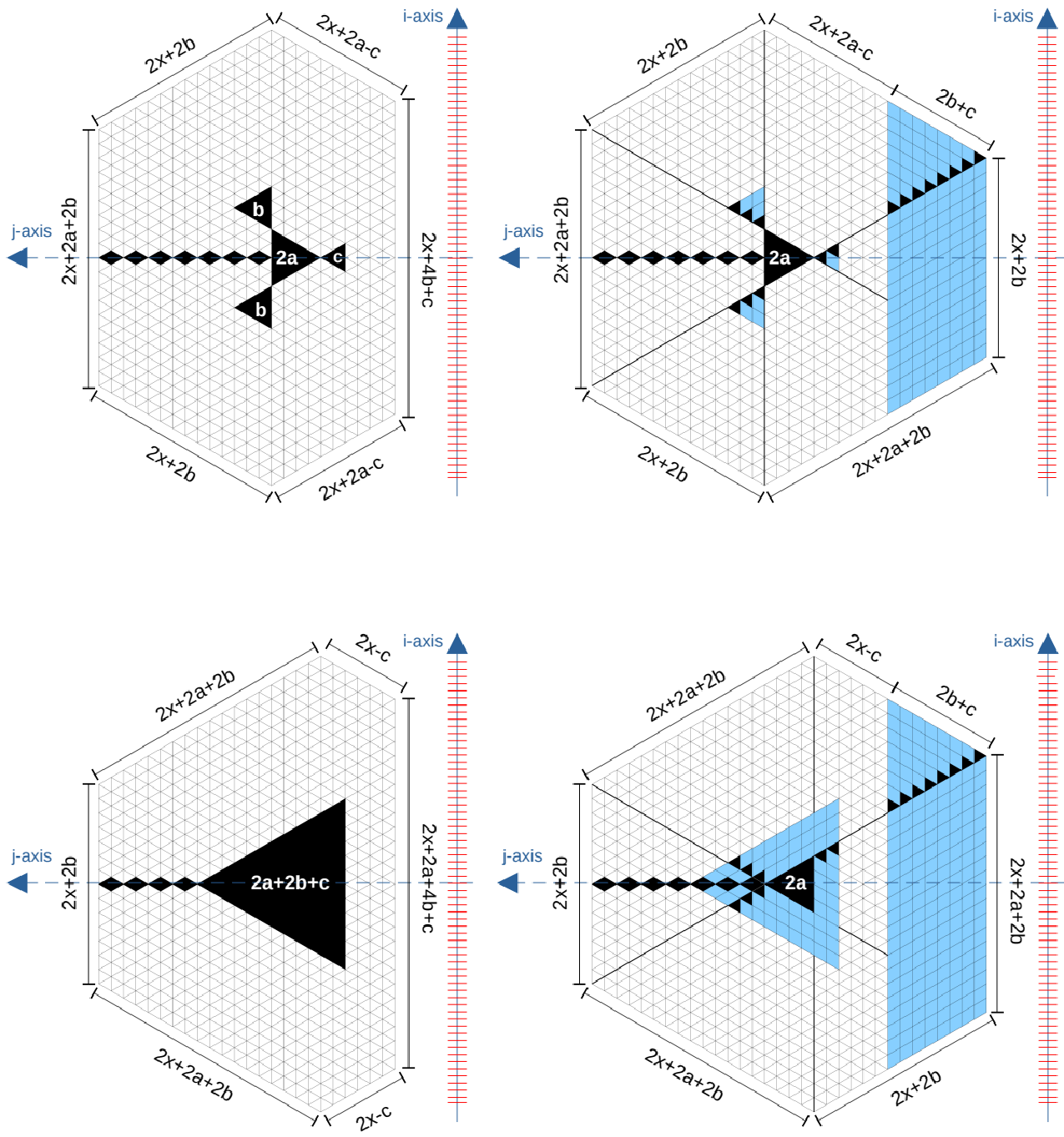}
    \caption{$P_{1}(a,b,c;x)$, $\overline{H}_{2x+2b,2a}^{i}(\mathbf{A},\mathbf{B},\mathbf{C})$, $H_{2x+2b,2a}^{i}(\mathbf{A},\mathbf{B},\mathbf{C})$ and $Q_{1}(a,b,c;x)$ (clockwise from the top left). Here, $a=2$, $b=3$, $c=2$, $x=4$, $A_{1}=B_{6}=[3]$, $A_{3}=[2]$, $B_{3}=[14]\setminus[6]$, and all other sets are empty.}
    \label{fde}
\end{figure}

\begin{proof}[Proof of Theorem \ref{tda}]
    First, notice that $P_{1}(a,b,c;x)$ has the same number of lozenge tilings as $\overline{H}_{2x+2b,2a}^{i}(\mathbf{A},\mathbf{B},\mathbf{C})$, where
    \begin{itemize}
        \item $A_{1}=B_{6}=[b]$,
        \item $A_{3}=[c]$,
        \item $B_{3}=[2x+2b]\setminus[2x-c]$, and
        \item all other sets are empty. 
    \end{itemize}
    This is because, after removing forced lozenges from $\overline{H}_{2x+2b,2a}^{i}(\mathbf{A},\mathbf{B},\mathbf{C})$, one obtains the region $P_{1}(a,b,c;x)$ (compare the two pictures at the top of Figure \ref{fde}). Furthermore, their tiling generating functions are the same, as all the forced lozenges are not horizontal and thus have weights $1$. Thus, we have
    \begin{equation}\label{edb}
        \M_{q}(\overline{H}_{2x+2b,2a}^{i}(\mathbf{A},\mathbf{B},\mathbf{C}))=\M_{q}(P_{1}(a,b,c;x)).
    \end{equation}
    If we consider the region $H_{2x+2b,2a}^{i}(\mathbf{A},\mathbf{B},\mathbf{C})$, then by Theorem \ref{tba}, we know the ratio of the tiling generating functions of $H_{2x+2b,2a}^{i}(\mathbf{A},\mathbf{B},\mathbf{C})$ and $\overline{H}_{2x+2b,2a}^{i}(\mathbf{A},\mathbf{B},\mathbf{C})$. More precisely, we have
    \begin{equation}\label{edc}
        \frac{\M_{q}(\overline{H}_{2x+2b,2a}^{i}(\mathbf{A},\mathbf{B},\mathbf{C}))}{\M_{q}(H_{2x+2b,2a}^{i}(\mathbf{A},\mathbf{B},\mathbf{C}))}=\frac{\displaystyle\prod_{i=1}^{2x+2b}\langle i\rangle_{q,2a}}{\Bigg[\displaystyle\prod_{i=1}^{x+b}\langle 2i\rangle_{q,2a}\Bigg]^{2}}\cdot\frac{\displaystyle\prod_{r\in R_{1}}\langle r\rangle_{q,2a}}{\displaystyle\prod_{l\in L_{1}}\langle l\rangle_{q,2a}},
    \end{equation}
    where $R_{1}=B_{3}$ and $L_{1}$ is a multiset that consists of elements of the three sets $A_{1}$, $A_{3}$, and $B_{6}$ (see the two pictures on the right in Figure \ref{fde}). One important observation is, if we delete all forced lozenges except the ones adjacent to the left side of the boundary hexagon from $H_{2x+2b,2a}^{i}(\mathbf{A},\mathbf{B},\mathbf{C})$, then we get the region $Q_{1}(a,b,c;x)$ (compare the two pictures at the bottom of Figure \ref{fde}). Thus, these two regions have the same number of lozenge tilings. However, their tiling generating functions are different, because some of the forced lozenges near the intrusion have weights different from $1$ (because they are horizontal). Since the product of the weights of these horizontal lozenges is $\Big[\prod_{i=1}^{b-1}(\langle i \rangle_{q}^{+})^{b-i}\Big]^2$, we have
    \begin{equation}\label{edd}
        \M_{q}(H_{2x+2b,2a}^{i}(\mathbf{A},\mathbf{B},\mathbf{C}))=\Bigg[\prod_{i=1}^{b-1}(\langle i \rangle_{q}^{+})^{b-i}\Bigg]^2\cdot\M_{q}(Q_{1}(a,b,c;x)).
    \end{equation}
    Combining \eqref{edb}--\eqref{edd}, we obtain \eqref{eda}. This completes the proof.
\end{proof}

\subsection{Case 2: Delete an intrusion and a symmetric shamrock \texorpdfstring{$S(2a+1,b,b,c)$}{with an odd core}}\label{subsec:4.2}

\begin{figure}
    \centering
    \includegraphics[width=1\textwidth]{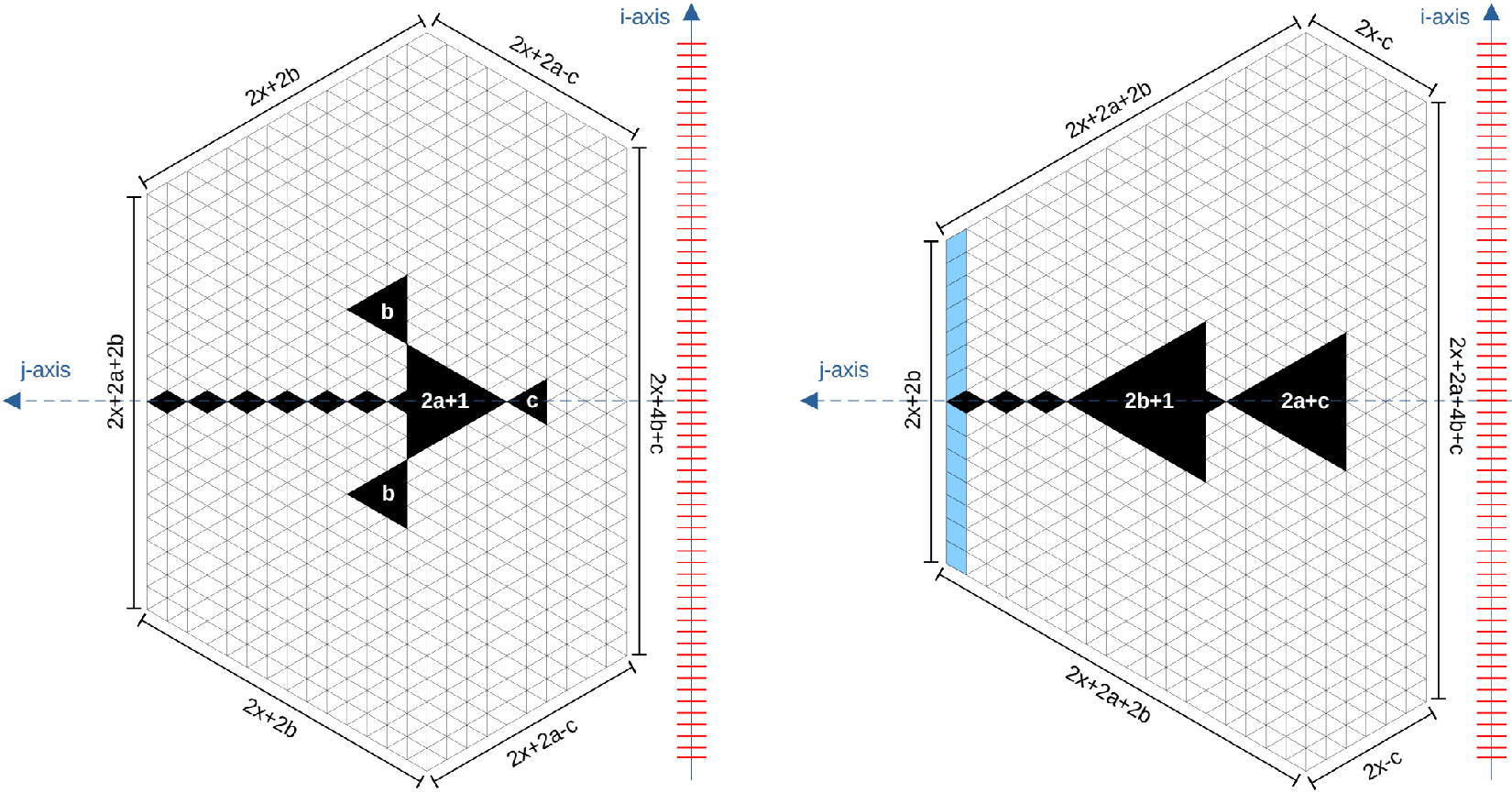}
    \caption{$P_{2}(a,b,c;x)$ (left) and $Q_{2}(a,b,c;x)$ (right). Here, $a=2$, $b=3$, $c=2$, and $x=4$.}
    \label{fdf}
\end{figure}

For nonnegative integers $a$, $b$, $c$, and $x$ such that $x\geq \max\{c,1\}$, we define two regions $P_{2}(a,b,c;x)$ and $Q_{2}(a,b,c;x)$, which are small modifications of $P_{1}(a,b,c;x)$ and $Q_{1}(a,b,c;x)$ we defined in the previous subsection. Recall that $P_{1}(a,b,c;x)$ is obtained from a prescribed hexagon by deleting an intrusion of length $2x+2b$ and a symmetric shamrock $S(2a,b,b,c)$. From the same hexagon, if we instead remove an intrusion of length $2x+2b-1$ and a symmetric shamrock $S(2a+1,b,b,c)$, as shown in the left picture in Figure \ref{fdf}, the resulting region is $P_{2}(a,b,c;x)$. Also, recall that $Q_{1}(a,b,c;x)$ is obtained from a prescribed hexagon by deleting an intrusion of length $2x$ and a left-pointing triangle of size $2a+2b+c$. From the same hexagon, if we remove an intrusion of length $2x-2$, a left-pointing triangle of size $2b+1$, a right-pointing unit triangle, and a left-pointing triangle of size $2a+c$ on the perpendicular bisector of its left side so that they are adjacent to each other, the resulting region is $Q_{2}(a,b,c;x)$ (see the right picture in Figure \ref{fdf}). We put the two new regions on the $(i,j)$-coordinate plane as we did for $P_{1}(a,b,c;x)$ and $Q_{1}(a,b,c;x)$. We show that the tiling generating functions of the two regions are related as follows.
\begin{thm}\label{tdb}
    For nonnegative integers $a$, $b$, $c$, and $x$ such that $x\geq \max\{c,1\}$,
    \begin{equation}\label{ede}
        \frac{\M_{q}(P_{2}(a,b,c;x))}{\M_{q}(Q_{2}(a,b,c;x))}=\frac{\displaystyle\prod_{i=1}^{2x+2b}\langle i\rangle_{q,2a}\Bigg[\displaystyle\prod_{i=1}^{b}(\langle i \rangle_{q}^{+})^{b+1-i}\Bigg]^{2}}{\Bigg[\displaystyle\prod_{i=1}^{x+b}\langle 2i\rangle_{q,2a}\Bigg]^{2}}\cdot\frac{\displaystyle\prod_{r\in R_{2}}\langle r\rangle_{q,2a}}{\displaystyle\prod_{l\in L_{2}}\langle l\rangle_{q,2a}},
    \end{equation}
    where $R_{2}=[2x+2b]\setminus[2x-c]$ and $L_{2}$ is a multiset that consists of elements of the three sets $[b+1]\setminus\{1\}$, $[b+1]\setminus\{1\}$, and $[c]$.
\end{thm}

We point out that the tiling generating function of $Q_{2}(a,b,c;x)$ is given by a simple product formula: this is because, after removing the left-most strip from the region (see the shaded lozenges in the right picture in Figure \ref{fdf}), we get a hexagonal region with a generalized intrusion removed (compare the right picture in Figure \ref{fdf} with the one on the left in Figure \ref{fdb}), the region whose tiling generating function is given by a simple product formula, as shown in \cite{BL1}. Therefore, combining it with Theorem \ref{tdb}, we can conclude that the tiling generating function of $P_{2}(a,b,c;x)$ is given by a simple product formula.

\begin{figure}
    \centering
    \includegraphics[width=1\textwidth]{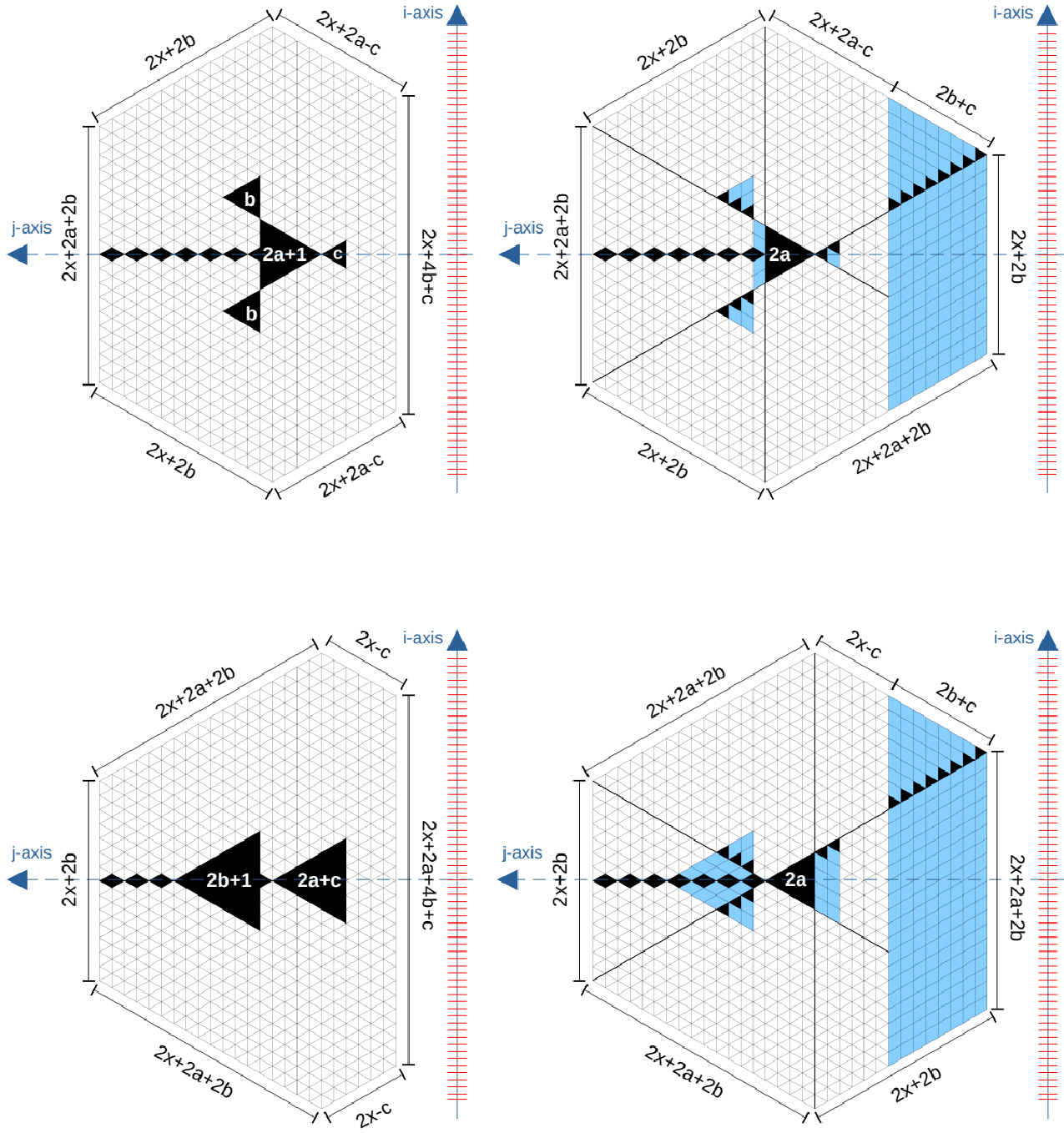}
    \caption{$P_{2}(a,b,c;x)$, $\overline{H}_{2x+2b,2a}^{i}(\mathbf{A},\mathbf{B},\mathbf{C})$, $H_{2x+2b,2a}^{i}(\mathbf{A},\mathbf{B},\mathbf{C})$ and $Q_{2}(a,b,c;x)$ (clockwise from the top left). Here, $a=2$, $b=3$, $c=2$, $x=4$, $A_{1}=B_{6}=[4]\setminus\{1\}$, $A_{3}=[2]$, $B_{3}=[14]\setminus[6]$, and all other sets are empty.}
    \label{fdg}
\end{figure}

\begin{proof}[Proof of Theorem \ref{tdb}]
    First, notice that $P_{2}(a,b,c;x)$ has the same number of lozenge tilings as $\overline{H}_{2x+2b,2a}^{i}(\mathbf{A},\mathbf{B},\mathbf{C})$, where
    \begin{itemize}
        \item $A_{1}=B_{6}=[b+1]\setminus\{1\}$,
        \item $A_{3}=[c]$,
        \item $B_{3}=[2x+2b]\setminus[2x-c]$, and
        \item all other sets are empty. 
    \end{itemize}
    This is because, after removing forced lozenges from $\overline{H}_{2x+2b,2a}^{i}(\mathbf{A},\mathbf{B},\mathbf{C})$, one obtains the region $P_{2}(a,b,c;x)$ (compare the two pictures at the top of Figure \ref{fdg}). Furthermore, their tiling generating functions are the same, as all the forced lozenges are not horizontal and thus have weights $1$. Thus, we have
    \begin{equation}\label{edf}
        \M_{q}(\overline{H}_{2x+2b,2a}^{i}(\mathbf{A},\mathbf{B},\mathbf{C}))=\M_{q}(P_{2}(a,b,c;x)).
    \end{equation}
    If we consider the region $H_{2x+2b,2a}^{i}(\mathbf{A},\mathbf{B},\mathbf{C})$, then by Theorem \ref{tba}, we know the ratio of the tiling generating functions of $H_{2x+2b,2a}^{i}(\mathbf{A},\mathbf{B},\mathbf{C})$ and $\overline{H}_{2x+2b,2a}^{i}(\mathbf{A},\mathbf{B},\mathbf{C})$. More precisely, we have
    \begin{equation}\label{edg}
        \frac{\M_{q}(\overline{H}_{2x+2b,2a}^{i}(\mathbf{A},\mathbf{B},\mathbf{C}))}{\M_{q}(H_{2x+2b,2a}^{i}(\mathbf{A},\mathbf{B},\mathbf{C}))}=\frac{\displaystyle\prod_{i=1}^{2x+2b}\langle i\rangle_{q,2a}}{\Bigg[\displaystyle\prod_{i=1}^{x+b}\langle 2i\rangle_{q,2a}\Bigg]^{2}}\cdot\frac{\displaystyle\prod_{r\in R_{2}}\langle r\rangle_{q,2a}}{\displaystyle\prod_{l\in L_{2}}\langle l\rangle_{q,2a}},
    \end{equation}
    where $R_{2}=B_{3}$ and $L_{2}$ is a multiset that consists of elements of the three sets $A_{1}$, $A_{3}$, and $B_{6}$ (see the two pictures on the right in Figure \ref{fdg}). One important observation is, if we delete all forced lozenges except the ones adjacent to the left side of the boundary hexagon from $H_{2x+2b,2a}^{i}(\mathbf{A},\mathbf{B},\mathbf{C})$, then we get the region $Q_{2}(a,b,c;x)$ (compare the two regions at the bottom of Figure \ref{fdg}). Thus, these two regions have the same number of lozenge tilings. However, their tiling generating functions are different, because some of the forced lozenges near the intrusion have weights different from $1$ (because they are horizontal). Since the product of the weights of these horizontal lozenges is $\Big[\prod_{i=1}^{b}(\langle i \rangle_{q}^{+})^{b+1-i}\Big]^2$, we have
    \begin{equation}\label{edh}
        \M_{q}(H_{2x+2b,2a}^{i}(\mathbf{A},\mathbf{B},\mathbf{C}))=\Bigg[\prod_{i=1}^{b}(\langle i \rangle_{q}^{+})^{b+1-i}\Bigg]^2\cdot\M_{q}(Q_{2}(a,b,c;x)).
    \end{equation}
    Combining \eqref{edf}--\eqref{edh}, we obtain \eqref{ede}. This completes the proof.
\end{proof}

\subsection{Case 3: Delete an intrusion and a flipped symmetric shamrock \texorpdfstring{$\overline{S}(2a,b,b,2c)$ or $\overline{S}(2a,b,b,2c+1)$}{with an even core}}\label{subsec:4.3}

\begin{figure}
    \centering
    \includegraphics[width=1\textwidth]{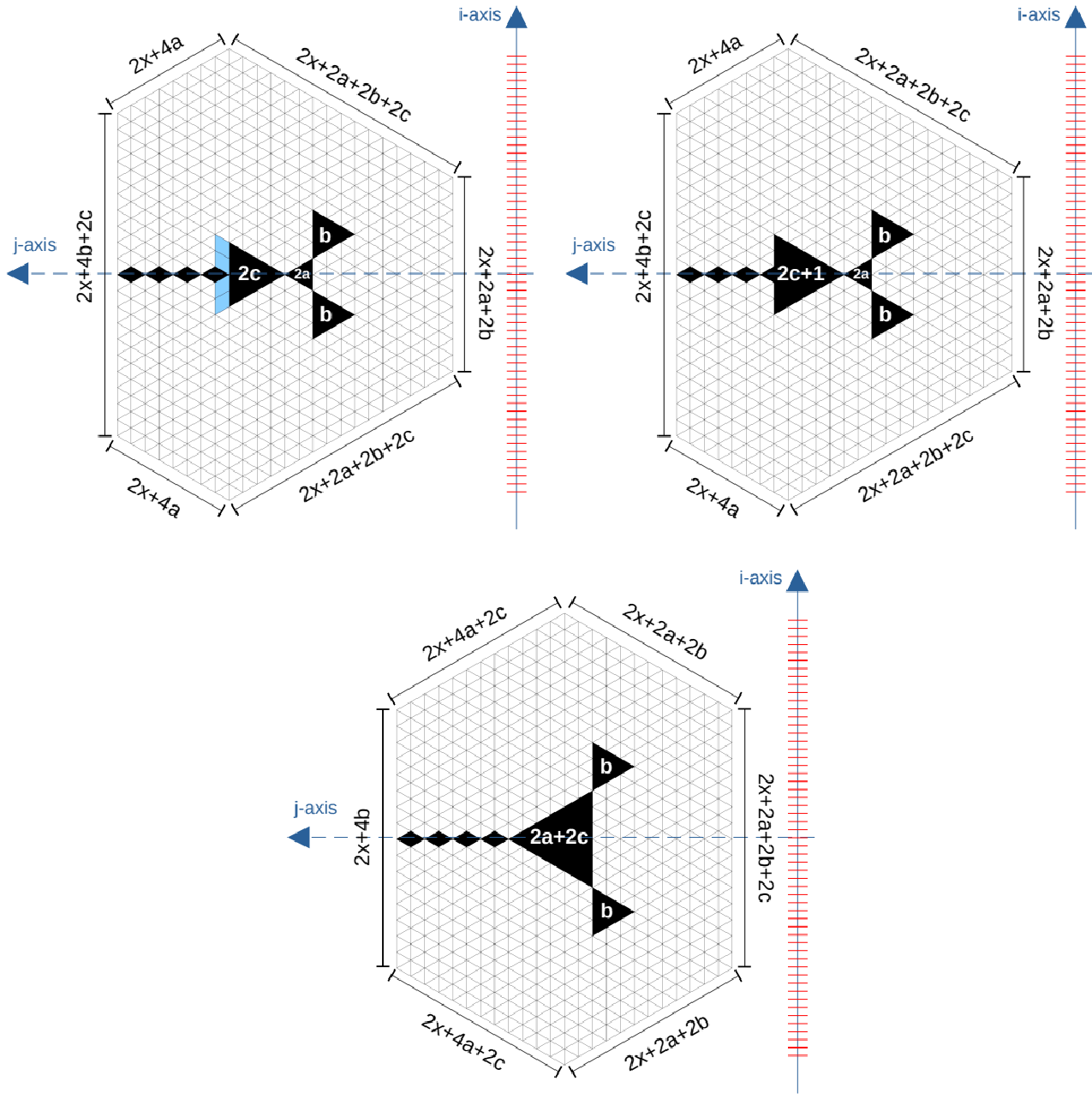}
    \caption{$P_{3}(a,b,c;x)$ (top left), $P'_{3}(a,b,c;x)$ (top right), and $Q_{3}(a,b,c;x)$ (bottom). Here, $a=1$, $b=3$, $c=2$, and $x=2$.}
    \label{fdh}
\end{figure}

For nonnegative integers $a$, $b$, $c$, and $x$ such that $b\geq a$, consider a hexagon with sides of length $2x+4b+2c$, $2x+4a$, $2x+2a+2b+2c$, $2x+2a+2b$, $2x+2a+2b+2c$, and $2x+4a$ clockwise from the left. From this region, we remove an intrusion of length $2x+4a$ and a flipped shamrock $\overline{S}(2a,b,b,2c)$ on the perpendicular bisector of the left side, then the resulting region is $P_{3}(a,b,c;x)$ (see the top left picture in Figure \ref{fdh}). If we instead remove an intrusion of length $2x+4a-1$ and a flipped shamrock $\overline{S}(2a,b,b,2c+1)$, the resulting region is $P'_{3}(a,b,c;x)$ (see the top right picture in Figure \ref{fdh}). To define their counterpart region, we consider a hexagon with sides of length $2x+4b$, $2x+4a+2c$, $2x+2a+2b$, $2x+2a+2b+2c$, $2x+2a+2b$, and $2x+4a+2c$ clockwise from the left. From this region, we remove an intrusion of length $2x+4a$ and a flipped shamrock $\overline{S}(2a+2c,b,b,0)$, then the resulting region is $Q_{3}(a,b,c;x)$ (see the bottom picture in Figure \ref{fdh}). We put the three new regions on the $(i,j)$-coordinate plane as before and define their tiling generating functions accordingly. 
\begin{thm}\label{tdc}
    For nonnegative integers $a$, $b$, $c$, and $x$ such that $b\geq a$,
    \begin{equation}\label{edi}
        \M_{q}(P_{3}(a,b,c;x))=\M_{q}(P'_{3}(a,b,c;x))
    \end{equation}
    and
    \begin{equation}\label{edj}
        \frac{\M_{q}(P_{3}(a,b,c;x))}{\M_{q}(Q_{3}(a,b,c;x))}=\frac{\displaystyle\prod_{i=1}^{2x+2a+2b}\langle i\rangle_{q,2c}}{\Bigg[\displaystyle\prod_{i=1}^{x+a+b}\langle 2i\rangle_{q,2c}\Bigg]^{2}}\cdot\frac{\displaystyle\prod_{r\in R_{3}}\langle r\rangle_{q,2c}}{\displaystyle\prod_{l\in L_{3}}\langle l\rangle_{q,2c}},
    \end{equation}
    where $R_{3}$ is the multiset that consists of elements of the two sets $[2a+b]\setminus[2a]$ and $[2a+b]\setminus[2a]$ and $L_{3}$ is the multiset that consists of elements of the three sets $[2a]$, $\{2x+4a+1,2x+4a+3,\ldots,2x+2a+2b-1\}$, and $\{2x+4a+1,2x+4a+3,\ldots,2x+2a+2b-1\}$.
\end{thm}

As mentioned at the beginning of this section, a flipped shamrock is a symmetric fern. Thus, $Q_{3}(a,b,c;x)$ is a hexagon with an intrusion and a symmetric fern removed, and thus its tiling generating function is given by a simple product formula, as shown in \cite{BL2} (compare the bottom picture in Figure \ref{fdh} with the one on the right in Figure \ref{fdb}). Thus, combining it with Theorem \ref{tdc}, we can conclude that the tiling generating functions of $P_3(a,b,c;x)$ and $P'_3(a,b,c;x)$ are given by simple product formulas.

\begin{figure}
    \centering
    \includegraphics[width=1\textwidth]{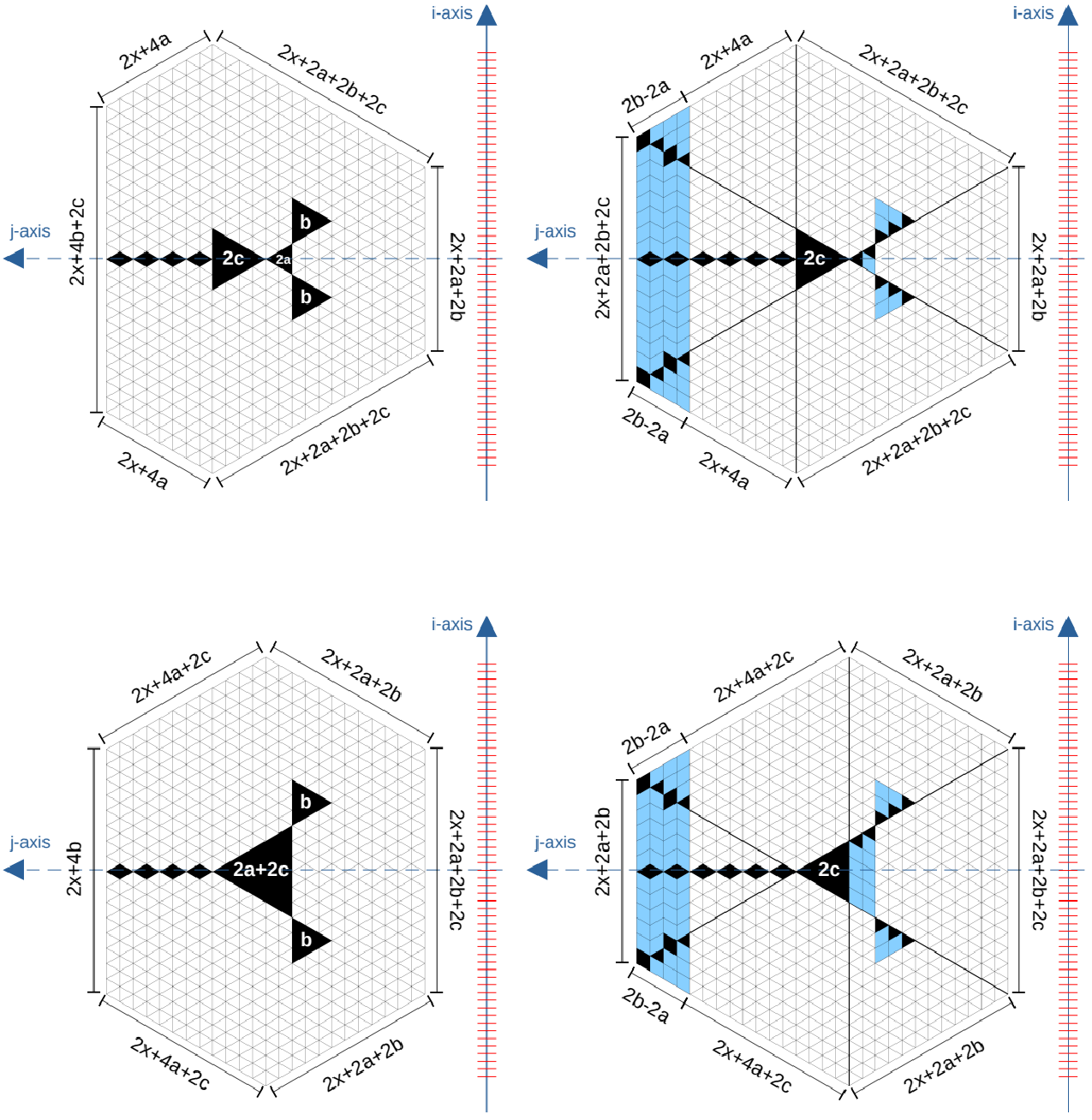}
    \caption{$P_{3}(a,b,c;x)$, $\overline{H}_{2x+2a+2b,2c}^{i}(\mathbf{A},\mathbf{B},\mathbf{C})$, $H_{2x+2a+2b,2c}^{i}(\mathbf{A},\mathbf{B},\mathbf{C})$ and $Q_{3}(a,b,c;x)$ (clockwise from the top left). Here, $a=1$, $b=3$, $c=2$, $x=2$, $A_{1}=B_{6}=[12]\setminus[8]$, $B_{1}=A_{6}=\{10, 12\}$, $B_{3}=A_{4}=[5]\setminus[2]$, $A_{3}=[2]$, and all other sets are empty.}
    \label{fdi}
\end{figure}

\begin{proof}[Proof of Theorem \ref{tdc}]
    We first prove \eqref{edi}. One can check that if one deletes forced lozenges between the intrusion and the symmetric shamrock from $P_{3}(a,b,c;x)$, the resulting region is $P'_{3}(a,b,c;x)$ (compare the two pictures at the top of Figure \ref{fdh}). Since none of these forced lozenges are horizontal, they are weighted by $1$ and thus the two regions $P_{3}(a,b,c;x)$ and $P'_{3}(a,b,c;x)$ have the same tiling generating functions. This completes the proof of \eqref{edi}.

    We now prove \eqref{edj}. Observe that $P_{3}(a,b,c;x)$ has the same number of lozenge tilings as the region $\overline{H}_{2x+2a+2b,2c}^{i}(\mathbf{A},\mathbf{B},\mathbf{C})$, where
    \begin{itemize}
        \item $A_{1}=B_{6}=[2x+2a+2b]\setminus[2x+4a]$,
        \item $B_{1}=A_{6}=\{2x+4a+2,2x+4a+4,\ldots,2x+2a+2b\}$,
        \item $B_{3}=A_{4}=[2a+b]\setminus[2a]$,
        \item $A_{3}=[2a]$, and
        \item all other sets are empty. 
    \end{itemize}
    This is because, after removing forced lozenges from $\overline{H}_{2x+2a+2b,2c}^{i}(\mathbf{A},\mathbf{B},\mathbf{C})$, one obtains the region $P_{3}(a,b,c;x)$ (compare the two pictures at the top of Figure \ref{fdi}). Furthermore, their tiling generating functions are the same, as all the forced lozenges are not horizontal and thus have weights $1$. Thus, we have
    \begin{equation}\label{edk}
        \M_{q}(\overline{H}_{2x+2a+2b,2c}^{i}(\mathbf{A},\mathbf{B},\mathbf{C}))=\M_{q}(P_{3}(a,b,c;x)).
    \end{equation}
    If we consider the region $H_{2x+2a+2b,2c}^{i}(\mathbf{A},\mathbf{B},\mathbf{C})$, then by Theorem \ref{tba}, we know the ratio of the tiling generating functions of $H_{2x+2a+2b,2c}^{i}(\mathbf{A},\mathbf{B},\mathbf{C})$ and $\overline{H}_{2x+2a+2b,2c}^{i}(\mathbf{A},\mathbf{B},\mathbf{C})$. More precisely, we have
    \begin{equation}\label{edl}
        \frac{\M_{q}(\overline{H}_{2x+2a+2b,2c}^{i}(\mathbf{A},\mathbf{B},\mathbf{C}))}{\M_{q}(H_{2x+2a+2b,2c}^{i}(\mathbf{A},\mathbf{B},\mathbf{C}))}=\frac{\displaystyle\prod_{i=1}^{2x+2a+2b}\langle i\rangle_{q,2c}}{\Bigg[\displaystyle\prod_{i=1}^{x+a+b}\langle 2i\rangle_{q,2c}\Bigg]^{2}}\cdot\frac{\displaystyle\prod_{r\in R'_{3}}\langle r\rangle_{q,2c}}{\displaystyle\prod_{l\in L'_{3}}\langle l\rangle_{q,2c}},
    \end{equation}
    where $R'_{3}$ is a multiset that consists of the elements of the four sets $B_{1}$, $B_{3}$, $A_{4}$, and $A_{6}$, and $L'_{3}$ is a multiset that consists of elements of the three sets $A_{1}$, $A_{3}$, and $B_{6}$ (see the two pictures on the right in Figure \ref{fdi}). One important observation is that if we delete all forced lozenges from $H_{2x+2a+2b,2c}^{i}(\mathbf{A},\mathbf{B},\mathbf{C})$, then we get the region $Q_{3}(a,b,c;x)$ (compare the two pictures at the bottom of Figure \ref{fdi}). Thus, these two regions have the same number of lozenge tilings. Furthermore, their tiling generating functions are the same, as none of the forced lozenges are horizontal, which means they are all weighted by $1$. Therefore, we have
    \begin{equation}\label{edm}
        \M_{q}(H_{2x+2a+2b,2c}^{i}(\mathbf{A},\mathbf{B},\mathbf{C}))=\M_{q}(Q_{3}(a,b,c;x)).
    \end{equation}
    Combining \eqref{edk}--\eqref{edm} and canceling out common factors, we obtain \eqref{edj}. This completes the proof.
\end{proof}

\subsection{Case 4: Delete an intrusion and a flipped symmetric shamrock \texorpdfstring{$\overline{S}(2a+1,b,b,2c)$ or $\overline{S}(2a+1,b,b,2c+1)$}{with an odd core}}\label{subsec:4.4}

\begin{figure}
    \centering
    \includegraphics[width=1\textwidth]{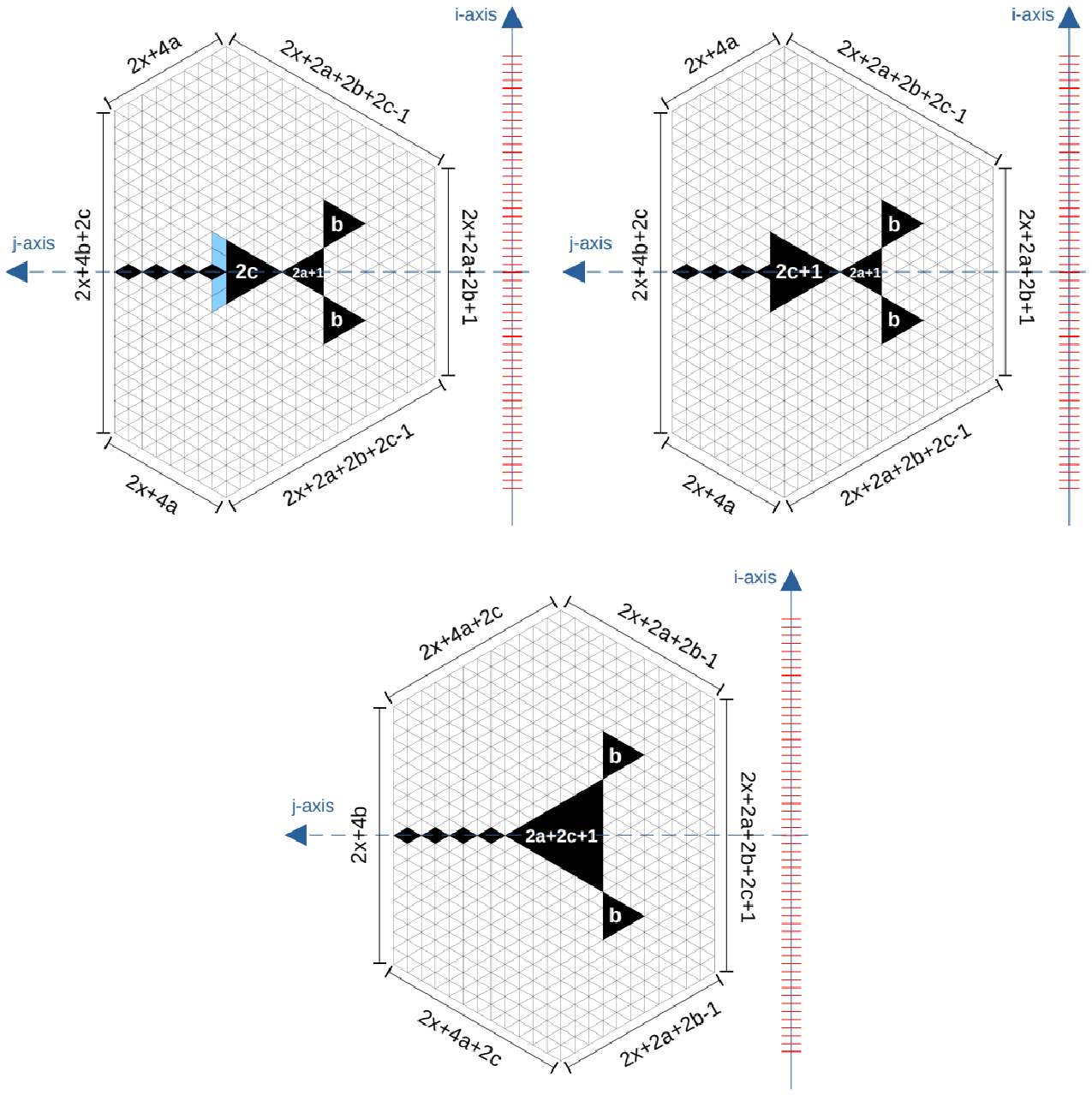}
    \caption{$P_{4}(a,b,c;x)$ (top left), $P'_{4}(a,b,c;x)$ (top right), and $Q_{4}(a,b,c;x)$ (bottom). Here, $a=1$, $b=3$, $c=2$, and $x=2$.}
    \label{fdj}
\end{figure}

For nonnegative integers $a$, $b$, $c$, and $x$ such that $b\geq a$, consider a hexagon with sides of length $2x+4b+2c$, $2x+4a$, $2x+2a+2b+2c-1$, $2x+2a+2b+1$, $2x+2a+2b+2c-1$, and $2x+4a$ clockwise from the left. From this region, we remove an intrusion of length $2x+4a$ and a flipped shamrock $\overline{S}(2a+1,b,b,2c)$ on the perpendicular bisector of the left side, then the resulting region is $P_{4}(a,b,c;x)$ (see the top left picture in Figure \ref{fdj}). If we instead remove an intrusion of length $2x+4a-1$ and a flipped shamrock $\overline{S}(2a+1,b,b,2c+1)$, the resulting region is $P'_{4}(a,b,c;x)$ (see the top right picture in Figure \ref{fdj}). To define their counterpart region, we consider a hexagon with sides of length $2x+4b$, $2x+4a+2c$, $2x+2a+2b-1$, $2x+2a+2b+2c+1$, $2x+2a+2b-1$, and $2x+4a+2c$ clockwise from the left. From this region, we remove an intrusion of length $2x+4a$ and a flipped shamrock $\overline{S}(2a+2c+1,b,b,0)$, then the resulting region is $Q_{4}(a,b,c;x)$ (see the bottom picture in Figure \ref{fdj}). We put the three new regions on the $(i,j)$-coordinate plane as before and define their tiling generating functions accordingly. 
\begin{thm}\label{tdd}
    For nonnegative integers $a$, $b$, $c$, and $x$ such that $b\geq a$,
    \begin{equation}\label{edn}
        \M_{q}(P_{4}(a,b,c;x))=\M_{q}(P'_{4}(a,b,c;x))
    \end{equation}
    and
    \begin{equation}\label{edo}
        \frac{\M_{q}(P_{4}(a,b,c;x))}{\M_{q}(Q_{4}(a,b,c;x))}=\frac{\displaystyle\prod_{i=1}^{2x+2a+2b}\langle i\rangle_{q,2c}}{\Bigg[\displaystyle\prod_{i=1}^{x+a+b}\langle 2i\rangle_{q,2c}\Bigg]^{2}}\cdot\frac{\displaystyle\prod_{r\in R_{4}}\langle r\rangle_{q,2c}}{\displaystyle\prod_{l\in L_{4}}\langle l\rangle_{q,2c}},
    \end{equation}
    where $R_{4}$ is the multiset that consists of elements of the two sets $([2a+b+1]\setminus[2a+1])\cup\{2x+2a+2b\}$ and $[2a+b+1]\setminus[2a+1]$ and $L_{4}$ is the multiset that consists of elements of the three sets $[2a+1]$, $\{2x+4a+1,2x+4a+3,\ldots,2x+2a+2b-1\}$, and $\{2x+4a+1,2x+4a+3,\ldots,2x+2a+2b-1\}$.
\end{thm}
Like $Q_{3}(a,b,c;x)$, $Q_{4}(a,b,c;x)$ is a hexagon with an intrusion and a symmetric fern removed (compare the bottom picture in Figure \ref{fdj} with the one on the right in Figure \ref{fdb}). Therefore, its tiling generating function is given by a simple product formula (as shown in \cite{BL2}). Thus, combining it with Theorem \ref{tdd}, we can conclude that the tiling generating functions of $P_{4}(a,b,c;x)$ and $P'_{4}(a,b,c;x)$ are given by simple product formulas.

\begin{figure}
    \centering
    \includegraphics[width=1\textwidth]{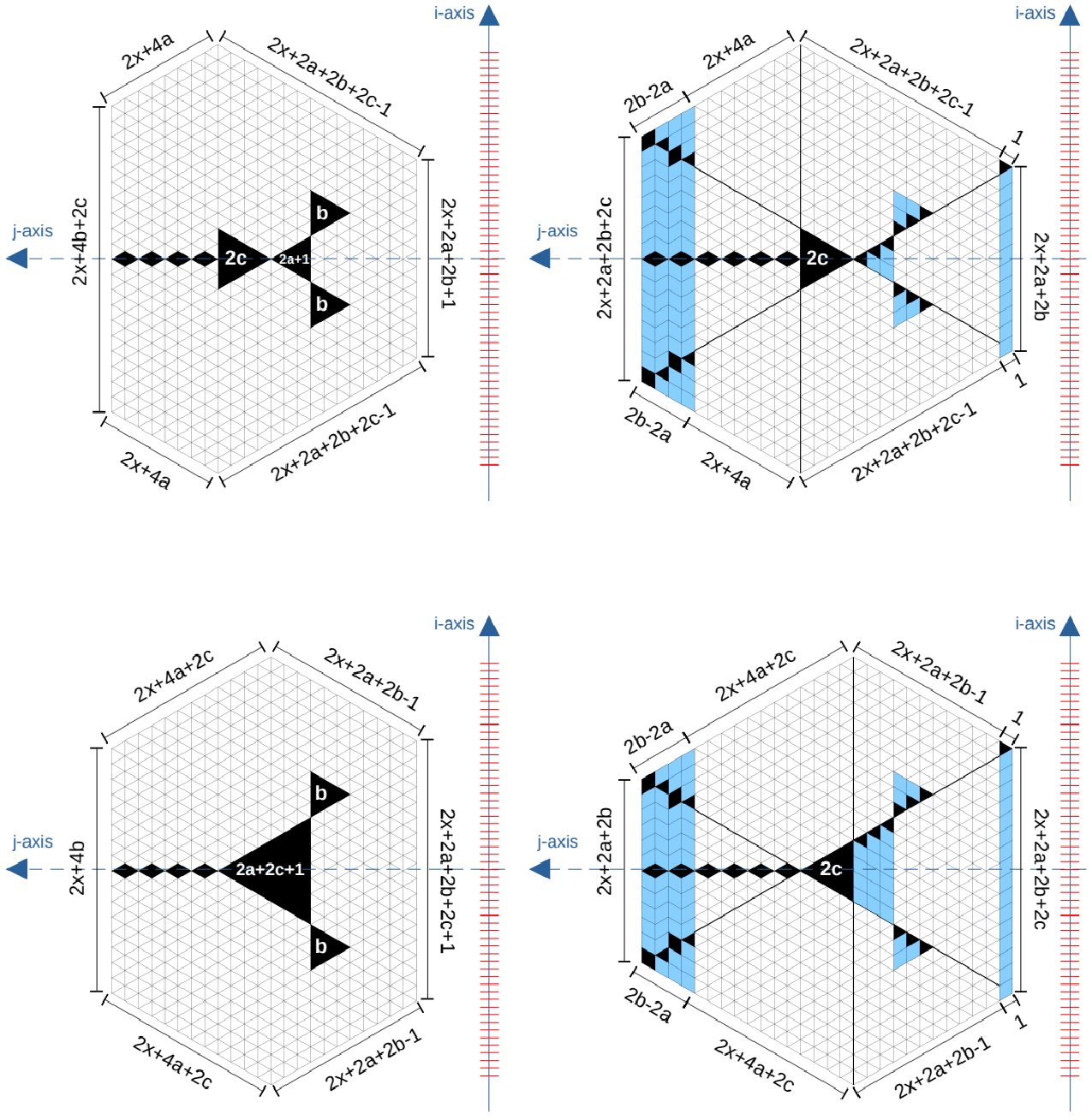}
    \caption{$P_{4}(a,b,c;x)$, $\overline{H}_{2x+2a+2b,2c}^{i}(\mathbf{A},\mathbf{B},\mathbf{C})$, $H_{2x+2a+2b,2c}^{i}(\mathbf{A},\mathbf{B},\mathbf{C})$ and $Q_{4}(a,b,c;x)$ (clockwise from the top left). Here, $a=1$, $b=3$, $c=2$, $x=2$, $A_{1}=B_{6}=[12]\setminus[8]$, $B_{1}=A_{6}=\{10, 12\}$, $B_{3}=([6]\setminus[3])\cup\{12\}$, $A_{4}=[6]\setminus[3]$, $A_{3}=[3]$, and all other sets are empty.}
    \label{fdk}
\end{figure}

\begin{proof}[Proof of Theorem \ref{tdd}]
    We first prove \eqref{edn}. One can check that if one deletes forced lozenges between the intrusion and the symmetric shamrock from $P_{4}(a,b,c;x)$, the resulting region is $P'_{4}(a,b,c;x)$ (compare the two pictures at the top of Figure \ref{fdj}). Since none of these forced lozenges are horizontal, they are weighted by $1$ and thus the two regions $P_{4}(a,b,c;x)$ and $P'_{4}(a,b,c;x)$ have the same tiling generating functions. This completes the proof of \eqref{edn}.

    We now prove \eqref{edo}. Observe that $P_{4}(a,b,c;x)$ has the same number of lozenge tilings as the region $\overline{H}_{2x+2a+2b,2c}^{i}(\mathbf{A},\mathbf{B},\mathbf{C})$, where
    \begin{itemize}
        \item $A_{1}=B_{6}=[2x+2a+2b]\setminus[2x+4a]$,
        \item $B_{1}=A_{6}=\{2x+4a+2,2x+4a+4,\ldots,2x+2a+2b\}$,
        \item $B_{3}=([2a+b+1]\setminus[2a+1])\cup\{2x+2a+2b\}$,
        \item $A_{4}=[2a+b+1]\setminus[2a+1]$,
        \item $A_{3}=[2a+1]$, and
        \item all other sets are empty. 
    \end{itemize}
    This is because, after removing forced lozenges from $\overline{H}_{2x+2a+2b,2c}^{i}(\mathbf{A},\mathbf{B},\mathbf{C})$, one obtains the region $P_{4}(a,b,c;x)$ (compare the two pictures at the top of Figure \ref{fdk}). Furthermore, their tiling generating functions are the same, as all the forced lozenges are not horizontal and thus have weights $1$. Thus, we have
    \begin{equation}\label{edp}
        \M_{q}(\overline{H}_{2x+2a+2b,2c}^{i}(\mathbf{A},\mathbf{B},\mathbf{C}))=\M_{q}(P_{4}(a,b,c;x)).
    \end{equation}
    If we consider the region $H_{2x+2a+2b,2c}^{i}(\mathbf{A},\mathbf{B},\mathbf{C})$, then by Theorem \ref{tba}, we know the ratio of the tiling generating functions of $H_{2x+2a+2b,2c}^{i}(\mathbf{A},\mathbf{B},\mathbf{C})$ and $\overline{H}_{2x+2a+2b,2c}^{i}(\mathbf{A},\mathbf{B},\mathbf{C})$. More precisely, we have
    \begin{equation}\label{edq}
        \frac{\M_{q}(\overline{H}_{2x+2a+2b,2c}^{i}(\mathbf{A},\mathbf{B},\mathbf{C}))}{\M_{q}(H_{2x+2a+2b,2c}^{i}(\mathbf{A},\mathbf{B},\mathbf{C}))}=\frac{\displaystyle\prod_{i=1}^{2x+2a+2b}\langle i\rangle_{q,2c}}{\Bigg[\displaystyle\prod_{i=1}^{x+a+b}\langle 2i\rangle_{q,2c}\Bigg]^{2}}\cdot\frac{\displaystyle\prod_{r\in R'_{4}}\langle r\rangle_{q,2c}}{\displaystyle\prod_{l\in L'_{4}}\langle l\rangle_{q,2c}},
    \end{equation}
    where $R'_{4}$ is a multiset that consists of the elements of the four sets $B_{1}$, $B_{3}$, $A_{4}$, and $A_{6}$, and $L'_{4}$ is a multiset that consists of elements of the three sets $A_{1}$, $A_{3}$, and $B_{6}$ (see the two pictures on the right in Figure \ref{fdk}). One important observation is that if we delete all forced lozenges from $H_{2x+2a+2b,2c}^{i}(\mathbf{A},\mathbf{B},\mathbf{C})$, then we get the region $Q_{4}(a,b,c;x)$ (compare the two pictures at the bottom of Figure \ref{fdk}). Thus, these two regions have the same number of lozenge tilings. Furthermore, their tiling generating functions are the same, as none of the forced lozenges are horizontal, which means they are all weighted by $1$. Therefore, we have
    \begin{equation}\label{edr}
        \M_{q}(H_{2x+2a+2b,2c}^{i}(\mathbf{A},\mathbf{B},\mathbf{C}))=\M_{q}(Q_{4}(a,b,c;x)).
    \end{equation}
    Combining \eqref{edp}--\eqref{edr} and canceling out common factors, we obtain \eqref{edo}. This completes the proof.
\end{proof}

\subsection{Case 5: General cases}\label{subsec:4.5} In Subsections \ref{subsec:4.1}--\ref{subsec:4.4}, we saw how hexagonal regions with intrusions and (flipped) symmetric shamrocks removed can be viewed as snowflake regions with intrusions and thus can be transformed (using Theorem \ref{tba}) into new regions whose tiling generating functions are known to be given by simple product formulas. More precisely,
\begin{itemize}
    \item if we deleted an intrusion and a symmetric shamrock, we transformed the resulting region into a hexagon with a generalized intrusion removed (see Subsections \ref{subsec:4.1} and \ref{subsec:4.2}) and
    \item if we deleted an intrusion and a flipped symmetric shamrock, we transformed the resulting region into a hexagon with an intrusion and a symmetric fern removed (see Subsections \ref{subsec:4.3} and \ref{subsec:4.4}).
\end{itemize}

\begin{figure}
    \centering
    \includegraphics[width=0.4\textwidth]{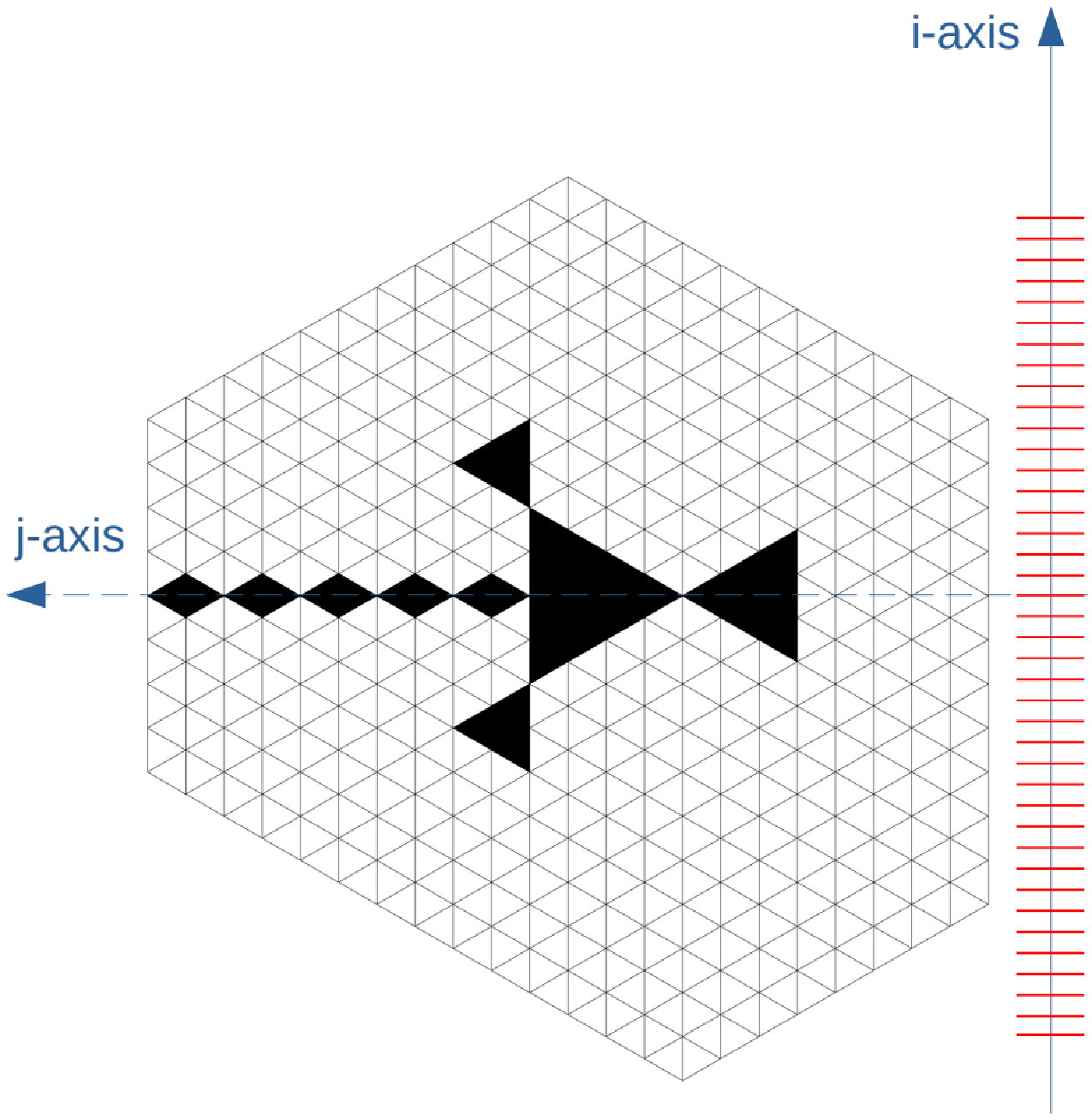}
    \caption{An example of the general region: an intrusion and a symmetric shamrock are removed from a generic hexagon, which is not symmetric.}
    \label{fdl}
\end{figure}

As mentioned earlier, we only showed this for some special cases: the boundary hexagons were symmetric, and the side lengths of the boundary hexagon and the intrusions were prescribed. In this subsection, we show that it is always the case. We delete an intrusion of arbitrary length and an arbitrary (flipped) symmetric shamrock from the perpendicular bisector of the left side of an arbitrary hexagon (for example, see the picture in Figure \ref{fdl}). We put the resulting region on the $(i,j)$-coordinate plane so that the perpendicular bisector of the left side is the $j$-axis. Then, we explain why the tiling generating function of this region is given by a simple product formula. The explanation consists of the following four steps.

\begin{figure}
    \centering
    \includegraphics[width=1\textwidth]{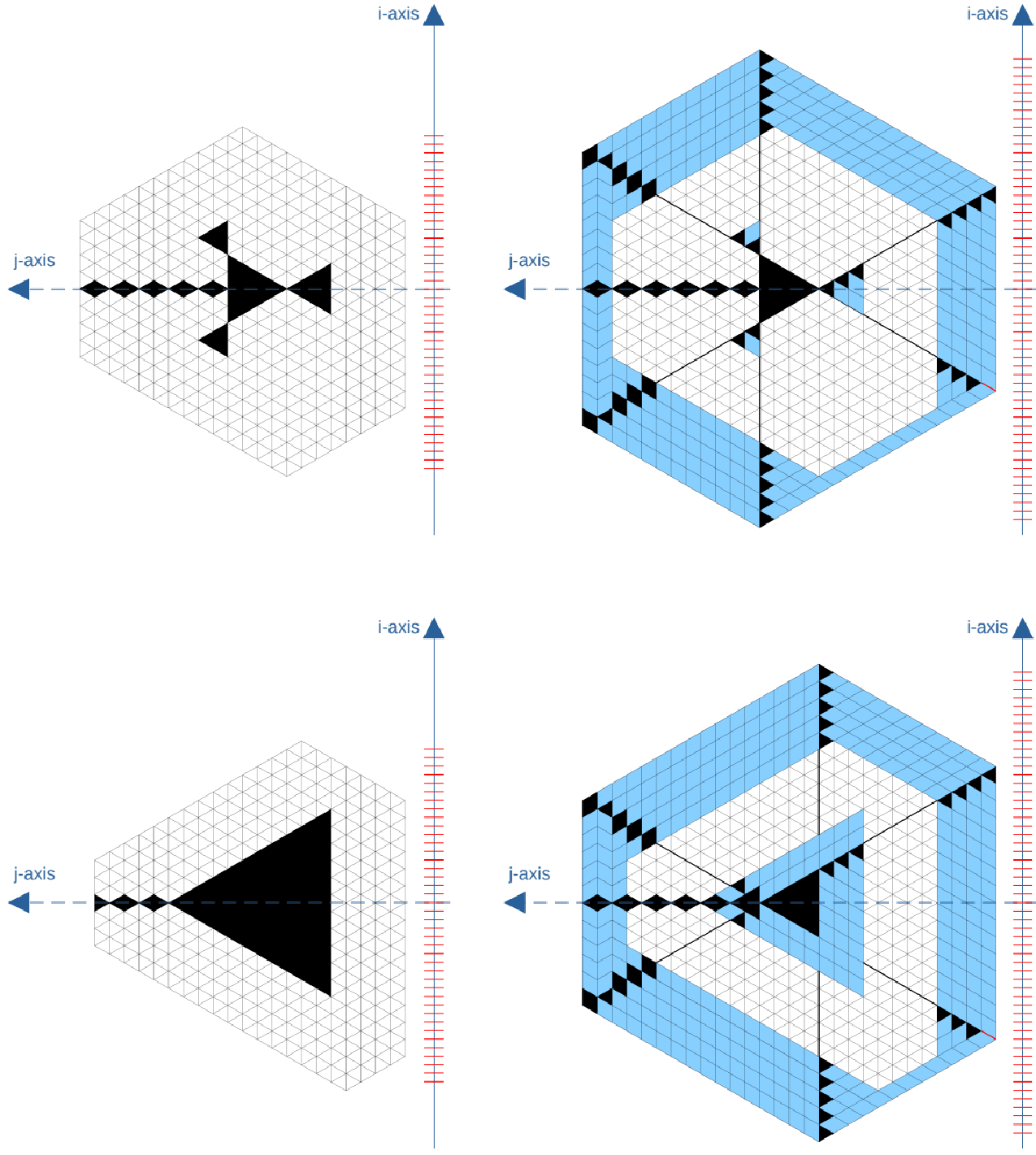}
    \caption{An illustration of how a general hexagonal region with an intrusion and a symmetric shamrock removed (from Figure \ref{fdl}) is transformed into a hexagon with a generalized intrusion removed. See the pictures clockwise from the top left.}
    \label{fdm}
\end{figure}

\textbf{Step 1:} We use an idea that is similar to the one that was used in \cite{CL2019doubly}, \cite{B1}, and \cite{L26}: given any hexagonal region with an intrusion and a (flipped) symmetric shamrock removed (denote the region by $P$), we can always find a snowflake region with an intrusion $\overline{H}_{n, 2x}^{i}(\mathbf{A},\mathbf{B},\mathbf{C})$ (with some suitable choices of the parameters $n$, $x$ and the tuples of sets $\mathbf{A},\mathbf{B},\mathbf{C}$) with the property that if we remove all forced lozenges from $\overline{H}_{n, 2x}^{i}(\mathbf{A},\mathbf{B},\mathbf{C})$, we obtain the region $P$ (see the two pictures on the top in Figure \ref{fdm}). Then, we have
\begin{equation}\label{eds}
    \alpha(q)\cdot \M_{q}(P)=\M_{q}(\overline{H}_{n, 2x}^{i}(\mathbf{A},\mathbf{B},\mathbf{C})),
\end{equation}
where $\alpha(q)$ is the product of the weights of all forced lozenges in $\overline{H}_{n, 2x}^{i}(\mathbf{A},\mathbf{B},\mathbf{C})$.

\textbf{Step 2:} We then consider the counterpart region $H_{n, 2x}^{i}(\mathbf{A},\mathbf{B},\mathbf{C})$ and apply Theorem \ref{tba} to deduce the ratio of the tiling generating functions of $H_{n, 2x}^{i}(\mathbf{A},\mathbf{B},\mathbf{C})$ and $\overline{H}_{n, 2x}^{i}(\mathbf{A},\mathbf{B},\mathbf{C})$ (see the two pictures on the right in Figure \ref{fdm}):
\begin{equation}\label{edt}
    \frac{\M_{q}(\overline{H}_{n, 2x}^{i}(\mathbf{A},\mathbf{B},\mathbf{C}))}{\M_{q}(H_{n, 2x}^{i}(\mathbf{A},\mathbf{B},\mathbf{C}))}=\frac{\displaystyle\prod_{i=1}^{n}\langle i\rangle_{q,2x}}{\Bigg(\displaystyle\prod_{i=1}^{\lfloor n/2\rfloor}\langle 2i\rangle_{q,2x}\Bigg)^{2}}\cdot\frac{\displaystyle\prod_{r\in R}\langle r\rangle_{q,2x}}{\displaystyle\prod_{l\in L}\langle l\rangle_{q,2x}}\cdot\frac{\displaystyle\prod_{r\in R_{v}}\langle r\rangle_{q,2x}^{+}}{\displaystyle\prod_{l\in L_{v}}\langle l\rangle_{q,2x}^{+}}.
\end{equation}

\textbf{Step 3:} We remove forced lozenges from $H_{n, 2x}^{i}(\mathbf{A},\mathbf{B},\mathbf{C})$ as we did in Figure \ref{fdm} (see the two pictures at the bottom of Figure \ref{fdm}). If we denote the resulting region by $Q$, then we have
\begin{equation}\label{edu}
    \beta(q)\cdot \M_{q}(Q)=\M_{q}(H_{n, 2x}^{i}(\mathbf{A},\mathbf{B},\mathbf{C})),
\end{equation}
where $\beta(q)$ is the product of the weights of all forced lozenges in $H_{n, 2x}^{i}(\mathbf{A},\mathbf{B},\mathbf{C})$. As we observed in Subsections \ref{subsec:4.1}--\ref{subsec:4.4}, the resulting region $Q$ is either a hexagon with a generalized intrusion removed (if we removed a symmetric shamrock when constructing $P$) or a hexagon with an intrusion and a symmetric fern removed (if we removed a flipped symmetric shamrock when constructing $P$). In both cases, the tiling generating function of $Q$ is given by a simple product formula by the results from \cite{BL1} or \cite{BL2}, respectively.

\textbf{Step 4:} Combining \eqref{eds}--\eqref{edu}, we have
\begin{equation}\label{edv}
    \frac{\M_{q}(P)}{\M_{q}(Q)}=\frac{\beta(q)}{\alpha(q)}\cdot\frac{\displaystyle\prod_{i=1}^{n}\langle i\rangle_{q,2x}}{\Bigg(\displaystyle\prod_{i=1}^{\lfloor n/2\rfloor}\langle 2i\rangle_{q,2x}\Bigg)^{2}}\cdot\frac{\displaystyle\prod_{r\in R}\langle r\rangle_{q,2x}}{\displaystyle\prod_{l\in L}\langle l\rangle_{q,2x}}\cdot\frac{\displaystyle\prod_{r\in R_{v}}\langle r\rangle_{q,2x}^{+}}{\displaystyle\prod_{l\in L_{v}}\langle l\rangle_{q,2x}^{+}}.
\end{equation}
Since $\M_{q}(Q)$ is given by a simple product formula, combining it with \eqref{edv}, we can conclude that $\M_{q}(P)$ is also given by a simple product formula.

Putting Steps 1--4 together, we obtain a combinatorial explanation of why the tiling generating functions of hexagons with intrusions and (flipped) symmetric shamrocks removed are given by simple product formulas.


\section*{AI Disclosure}
The authors used AI (Gemini for Education) to assist with proofreading, grammar checking, and identifying and fixing minor errors. All mathematical content was produced and verified by the authors, who take full responsibility for the content of the paper.

\bibliography{bibliography}{}
\bibliographystyle{abbrv}

\end{document}